\documentclass[11pt,a4paper]{amsart}
\usepackage[a4paper,margin=2.54cm,marginparwidth=2cm]{geometry}

\usepackage[english]{babel} 
\usepackage{microtype}  %
\usepackage{amsmath, amssymb, amsthm}  %
\usepackage{mathtools}  %
\usepackage{centernot}  %
\usepackage[textwidth=2cm]{todonotes}
\usepackage{enumitem}   %
\usepackage{graphicx}   %
\usepackage{xcolor}     %
\usepackage{float}      %

\usepackage[english=american,autostyle]{csquotes}  %
\MakeOuterQuote{"}

\usepackage[
    backend=biber,
    style=alphabetic,
    giveninits=false, 
    isbn=false,
    doi=false,
    url=true,
    maxbibnames=10,
]{biblatex}

\DeclareFieldFormat[article,inbook,incollection,inproceedings,patent,thesis,unpublished]{title}{#1}
\DeclareFieldFormat[inbook, article,inproceedings,incollection,unpublished,thesis]{title}{\mkbibitalic{#1}}
\DeclareFieldFormat[book]{title}{#1}
\DeclareFieldFormat[inproceedings]{booktitle}{\mkbibitalic{#1}}
\DeclareFieldFormat[inbook, incollection]{booktitle}{#1}

\DefineBibliographyStrings{english}{
  byeditor = {edited by},
  editor   = {editor},
  editors  = {editors},
  chapter = {chapter}
}
\DeclareFieldFormat[article]{volume}{\textbf{#1}}
\DeclareFieldFormat[article]{number}{(#1)}
\renewbibmacro*{journal+issuetitle}{%
  \usebibmacro{journal}%
  \setunit*{\addspace}%
  \printfield{volume}%
  \printfield{number}%
  \setunit{\addcomma\space}%
  \usebibmacro{date}%
  \setunit{\addcomma\space}%
  \usebibmacro{issue}%
  \newunit}
\DeclareFieldFormat{url}{\url{#1}}

\numberwithin{equation}{section}

\theoremstyle{plain}
\newtheorem{theorem}{Theorem}[section]  
\newtheorem{claim}{Claim}[theorem]
\newtheorem{lemma}[theorem]{Lemma}
\newtheorem{proposition}[theorem]{Proposition}

\newtheorem{observation}[theorem]{Observation}
\newtheorem{corollary}[theorem]{Corollary}

\theoremstyle{definition}
\newtheorem{definition}[theorem]{Definition}

\theoremstyle{remark}
\newtheorem*{remark}{Remark}

\newtheorem*{example*}{Example}

\let\emptyset\varnothing

\renewcommand{\mid}{\,|\,}

\newcommand{\xset}[2]{\{#1 \mid #2\}}
\newcommand{\indset}[2]{{\bigl\langle}{#1 \mid #2}{\bigr\rangle}}

\newcommand{\textiff}{if{}f}  %

\newcommand{\restr}{\restriction}

\newcommand{\dom}{\operatorname{Dom}}
\newcommand{\range}{\operatorname{Rng}}
\newcommand{\h}{\operatorname{ht}}  %
\newcommand{\rr}{\operatorname{r}}  %
\newcommand{\ims}{\operatorname{ims}} %
\newcommand{\Sbor}{\mathcal S} %
\newcommand{\str}{\operatorname{STR}}  %
\newcommand{\es}{\operatorname{ES}}  %
\newcommand{\dens}{\operatorname{dens}}  %
\newcommand{\sss}{\operatorname{SS}}  %
\newcommand{\sd}{\operatorname{SD}}  %
\newcommand{\ds}{\operatorname{DS}}  %
\newcommand{\cat}{{^\frown}}  %
\newcommand{\lex}{<_{\rm lex}}  %

\newcommand{\bt}{\mathbf T}
\newcommand{\bs}{\mathbf S}
\newcommand{\bu}{\mathbf U}
\newcommand{\bw}{\mathbf W}

\newcommand{\bv}{\mathbf V}

\newcommand{\B}{\mathcal B}
\newcommand{\A}{\mathcal A}

\renewcommand{\bf}{\mathbf f}
\newcommand{\bg}{\mathbf g}
\newcommand{\bh}{\mathbf h}

\newcommand{\Emb}{\mathop{\mathrm{Emb}}\nolimits}
\newcommand{\Alphabet}{\Sigma}
\newcommand{\posstr}[1]{\mathbf{#1}} %

\usepackage[unicode,hidelinks]{hyperref} 
\hypersetup{
  pdftitle={Milliken's theorem for trees with boring extensions},
  pdfauthor={Jan Hubi\v{c}ka, Mat\v{e}j Kone\v{c}n\'y and Jakub Smol{\'i}k}
}

\newif\ifshowvalidation
\newif\ifvalidationinline

\newcommand{\ValidationMarkersMargin}{\showvalidationtrue\validationinlinefalse}

\ValidationMarkersMargin

\makeatletter
\newcommand{\ValidationSilent}{%
  \ifhmode\@bsphack\@esphack\fi%
}
\makeatother

\newskip\ValidationBeforeMarkSkip
\newcount\ValidationBeforeMarkSpaceFactor
\newcommand{\ValidationMargin}[1]{%
  \ifhmode%
    \ValidationBeforeMarkSkip=\lastskip%
    \ifdim\ValidationBeforeMarkSkip>0pt\relax
      \ValidationBeforeMarkSpaceFactor=\spacefactor%
      \unskip%
      \marginpar{#1}%
      \hskip\ValidationBeforeMarkSkip%
      \spacefactor=\ValidationBeforeMarkSpaceFactor\relax
      \ignorespaces%
    \else%
      \marginpar{#1}%
    \fi%
  \else%
    \marginpar{#1}%
  \fi%
}

\newcommand{\ValidationDetails}[1]{%
  \ifvalidationinline%
    \ifdefined\BoringMillikenReview#1\else\ValidationSilent\fi%
  \else\ValidationSilent\fi%
}

\newcommand{\leanrepo}{https://github.com/janhubicka/lean-boring-milliken}
\newcommand{\leancommit}{410a5aed83568e53d04be8a75c054916c4c34069}
\newcommand{\ValidationLink}[6]{%
  \ifshowvalidation%
    \ifvalidationinline%
      \todo[inline,color=#3]{\textbf{#1.}\enspace
        \href{#5}{\textbf{Lean statement}}\enspace\nolinkurl{#6}}%
    \else%
      \ValidationMargin{\raggedright\href{#5}{%
        \textcolor{#2}{\sffamily\bfseries\scriptsize #4}}}%
    \fi%
  \else\ValidationSilent\fi%
}
\newcommand{\ValidationVerified}[2]{%
  \ValidationLink{Verified Lean statement}{green!45!black}{green!9}%
    {Lean\,\ensuremath{\checkmark}}{#1}{#2}}
\newcommand{\ValidationRelative}[2]{%
  \ValidationLink{Relative Lean verification}{green!55!black}{green!7}%
    {Lean\,rel.}{#1}{#2}}

\newcommand{\leanverifiedat}[3]{%
  \ValidationVerified{\leanrepo/blob/\leancommit/#1\#L#2}{#3}}

\newcommand{\leaninterfaceat}[3]{%
  \ValidationRelative{\leanrepo/blob/\leancommit/#1\#L#2}{#3}}

\title{Milliken's theorem for trees with boring extensions}
\author{Jan Hubi\v{c}ka}
\address[J.H.]{Department of Applied Mathematics (KAM), Faculty of Mathematics and Physics, Charles University, Prague, Czech Republic}
\email{hubicka@kam.mff.cuni.cz}
\author{Mat\v{e}j Kone\v{c}n\'y}
\address[M.K.]{Department of Applied Mathematics (KAM), Faculty of Mathematics and Physics, Charles University, Prague, Czech Republic}
\email{matej@kam.mff.cuni.cz}
\author{Jakub Smol{\'i}k}
\address[J.S.]{Department of Applied Mathematics (KAM), Faculty of Mathematics and Physics, Charles University, Prague, Czech Republic}
\email{smolikj@kam.mff.cuni.cz}
\thanks{All authors were supported by project 25-15571S of the Czech Science Foundation (GA\v{C}R). J.H. was also supported by a project that has received funding from the European Research Council (ERC) under the European Union's Horizon 2020 research and innovation programme (grant agreement no.~810115, DYNASNET)}
\date{\today}

\begin{document}

\begin{abstract}
    We generalize the Halpern--L\"auchli theorem and Milliken's tree theorem by prescribing which extensions may be used on the levels skipped by a strong subtree. The choice of an extension of one node may depend on the extensions chosen for the other nodes, even in different trees. We require that the allowed extension maps be closed under restrictions and that the successor used to complete a map at a node may be chosen depending only on the part of the map lexicographically to its left. Using a combinatorial proof that works only with level products, we establish the Halpern--L\"auchli theorem in this setting and deduce that both restricted strong product subtrees and a richer variant, \emph{extension schemes}, form topological Ramsey spaces.

    As an application, we give a direct Halpern–Läuchli proof that the universal homogeneous partial order has finite big Ramsey degrees.
    
    Finally, while a density version fails for general boring extension systems, we prove a quantitative density Halpern--L\"auchli theorem for pruned trees with bounded branching. For a fixed branching bound, height, and density, we improve the previously published Ackermann-type dependence on the number of trees to a doubly exponential one. This yields density results for independent boring extension systems. The proof also gives a strong correlation theorem and a density theorem for sets on a single level.

\end{abstract}

\maketitle
\tableofcontents

\section{Introduction}

Suppose that we are building a strong subtree of the binary tree and
that we want to skip a level. We have to choose, for each of the nodes that will be extended, whether to go left or right. What happens if we are
allowed to go right at most once among all these nodes? More generally,
we may prescribe, separately for each level, a hereditary family of
sets of nodes at which we are allowed to go right simultaneously.
We prove a version of Milliken's tree theorem~\cite{milliken} for such restricted strong subtrees. 

Our motivation comes from recent developments in structural Ramsey theory, in particular the study of big Ramsey degrees and big Ramsey structures (see the surveys~\cite{dobrinen-survey,hubicka-zucker,hubicka-konecny}). A powerful approach to big Ramsey problems is to represent countable structures by trees of types and to study Ramsey properties of the resulting coding trees. In particular, Dobrinen developed strong coding trees to establish finiteness of the big Ramsey degrees of the universal homogeneous triangle-free graph~\cite{dobrinen} and, subsequently, of all Henson graphs~\cite{dobrinen-henson}. Zucker~\cite{zucker} obtained finite big Ramsey degrees for binary free amalgamation classes given by finitely many forbidden irreducible structures, using aged embeddings between coding trees. In such applications, arbitrary choices of extensions on the levels skipped by a strong subtree need not preserve the relevant structural information. This motivates Ramsey theorems in which we prescribe which simultaneous extensions of nodes are permitted.

One abstract framework for constrained embeddings of trees is the Ramsey theorem for trees with a successor operation~\cite{successor}, which unifies Milliken's theorem for regularly branching trees with the Carlson--Simpson theorem~\cite{carlson-simpson}. The notion of boring extensions originates in this framework~\cite[Section~6]{successor}. Here we develop a different axiomatization, allowing trees which are not regularly branching, and obtain topological Ramsey spaces. It is built directly around the combinatorial dense-matrix proof of the Halpern--L\"auchli theorem of Todor\v{c}evi\'c~\cite[Chapter~3 and Section~6.1]{todor} and Unger~\cite{unger}. A different combinatorial proof, due to Argyros, Felouzis and Kanellopoulos~\cite{afk}, is presented by Dodos and Kanellopoulos~\cite[Section~3.1]{dodos-kanellopoulos}.

We also extend the density Halpern--L\"auchli theorem
of Dodos, Kanellopoulos and Karagiannis~\cite{density-hl-dkk}
and its uniform finite version due to Dodos, Kanellopoulos
and Tyros~\cite{density-hl-dkt} from constantly branching trees to
pruned trees with bounded branching.
Our self-contained proof yields an elementary upper bound for the uniform finite density Halpern--L\"auchli numbers,
substantially improving the previously published general bound even for $b$-branching trees.
In particular, for fixed branching bound, height and density, we improve
the Ackermann-type dependence on the number of trees
in~\cite{density-hl-dkt} to a doubly exponential one.
We use this result to obtain a density pigeonhole principle
for independent boring extension systems, as well as a short proof of a strengthening of the strong correlation theorem of Dodos, Kanellopoulos and Tyros~\cite{density-hl-correlation}.

Our results are motivated by applications to particular classes of relational structures. We mostly leave them to future work, with one exception: In Section~\ref{sec:posets} we give a new proof of the finiteness of the big Ramsey degrees of the universal homogeneous partial order~\cite{hubicka-parameter-spaces,balko-et-al-posets}. To our knowledge, this is the first proof of this result which does not use the Carlson--Simpson theorem. We also obtain a Ramsey theorem for the corresponding coding trees using extension schemes.

\subsection{Tree terminology and notation}

A \emph{tree} is a partially ordered set $(T,\le)$ such that for every $x\in T$, the set $\xset{y\in T}{y<x}$ is a finite chain, and there exists a unique minimal element called the \emph{root} of $T$, denoted by $\rr(T)$. If there are more minimal elements, we call $T$ a \emph{forest}. Given a node $x\in T$, we denote by $|x|_T\coloneqq |\xset{y\in T}{y< x}|$ the \emph{level} of $x$ in $T$. The $n$-th level of $T$ is $T(n)\coloneqq \xset{x\in T}{|x|_T=n}$. The \emph{height} $\h(T)$ of $T$ is the least $n$ such that $T(n)=\emptyset$, or $\omega$ if no such finite $n$ exists.

If $x\le y$, we say that $y$ \emph{extends} $x$. The \emph{cone} above $x\in T$ is the subtree $T_x\coloneqq \xset{y\in T}{x\le y}$. For $k\le |x|_T$ we write $x\restr k$ for the unique $y\le x$ at level $k$. We call $y$ an \emph{immediate successor} of $x$ in $T$ if $x<y$ and there is no $t\in T$ such that $x<t<y$. We write $\ims_T(x)$ for the set of all immediate successors of $x$ in $T$ and put $\ims_T[X]\coloneqq \bigcup_{x\in X}\ims_T(x)$. All trees in this paper are \emph{finitely branching}, meaning that $\ims_T(x)$ is always finite. A tree $T$ has \emph{bounded branching} if there is $b<\omega$ such that $|\ims_T(x)|\le b$ for every $x\in T$, and is \emph{$b$-branching} if $|\ims_T(x)|=b$ for every $x\in T$. A tree is \emph{pruned} if every node has an immediate successor, and \emph{regularly branching} if $|\ims_T(x)|=|\ims_T(y)|$ whenever $|x|_T=|y|_T$.

A \emph{subtree} of $T$ is a subset $S\subseteq T$ that is a tree
with the inherited order. We only consider subtrees admitting a
\emph{level function}, a strictly increasing map
$\lambda:\h(S)\to\h(T)$ such that $S(k)\subseteq T(\lambda(k))$
for every $k<\h(S)$. A subtree $S$ of a pruned tree $T$ is
\emph{strong} if for every $k$ with $k+1<\h(S)$, every $x\in S(k)$
and every $y\in\ims_T(x)$, there is a unique $y'\in S(k+1)$ extending
$y$. We denote the set of all strong subtrees of $T$ of height $n$
by $\str_n(T)$, where $0<n\le\omega$.

\subsection{Products of trees and extension maps}

Let $0<d<\omega$ and let $\mathbf T=(T_0,\dots,T_{d-1})$ be a sequence of pruned trees. We assume that the trees are disjoint and write $T$ for their disjoint union, the \emph{underlying forest} of $\mathbf T$. In particular, $T(n)=\bigcup_{i<d}T_i(n)$. We use the same notation for
levels, cones, and immediate successors in the forest as in a tree. The \emph{level product} of
$\bt$ is
\[
  \prod_{i<d}T_i=\bigcup_{n\in\omega}
       \bigl(T_0(n)\times\cdots\times T_{d-1}(n)\bigr),
\]
ordered coordinate-wise. We write $|\bar x|_{\mathbf T}$ for the common level of all the nodes in the tuple $\bar x=(x_0,\dots,x_{d-1})$ and identify $\bar x$ with the set $\xset{x_i}{i<d}$ whenever convenient. We write $\bar x\cat t$ for the tuple obtained by appending $t$ to $\bar x$. We use the same conventions for sequences of trees indexed by an arbitrary nonempty finite set.
\leaninterfaceat{BoringMilliken/Forest.lean}{35}{OrderedForest: actual ambient forests with coherent level enumerations assumed}

A \emph{strong product subtree} of height $0<n\le \omega$ is a sequence $\mathbf S=(S_0,\dots,S_{d-1})$ of strong subtrees $S_i\in \str_n(T_i)$ that share the same level function. We write $\str_n(\mathbf T)$ for the set of all such $\mathbf S$.

The Halpern--L\"auchli theorem and Milliken's tree theorem are the following statements. 

\begin{theorem}[Halpern--L\"auchli~{\cite{hl}}]
    For every finite coloring of $\prod_{i<d}T_i$, there is $\mathbf S\in\str_\omega(\mathbf T)$ such that $\prod_{i<d}S_i$ is monochromatic.
\end{theorem}

\begin{theorem}[Milliken~{\cite{milliken}}]
    For every $0<n<\omega$ and every finite coloring of $\str_n(\mathbf T)$, there is $\mathbf S\in\str_\omega(\mathbf T)$ such that $\str_n(\mathbf S)$ is monochromatic.
\end{theorem}

Let $X\subseteq T(n)$ and $h\ge n$. An \emph{extension map} $f:X\to T(h)$ sends each $x\in X$ to an extension $y\ge x$ at level $h$. If $X=T(n)$, we say that $f$ is \emph{full}, and if $h=n+1$, we say that $f$ is \emph{basic}. Every extension map is a composition of basic ones. More precisely, at level $n\le k<h$ it determines a basic extension map $f_k$ from level $k$ to $k+1$ by sending $f(x)\restr k$ to $f(x)\restr(k+1)$ for each $x\in X$. Given a tuple $\bar x\subseteq X$, we write $f[\bar x]$ for the tuple obtained by applying $f$ coordinate-wise.

A tuple $\bar x\in\prod_{i<d}T_i$ determines the extension map $\rr(T_i)\mapsto x_i$, $i<d$. A strong product subtree $\mathbf S\in\str_n(\mathbf T)$ with level function $\lambda$ determines a sequence of extension maps $\indset{\sigma_k}{k<n}$. The first map $\sigma_0:T(0)\to S(0)$ is given by the tuple of roots of $\mathbf S$. For $1\le k<n$, the map
\[
  \sigma_k:\ims_T[S(k-1)]\to S(k)
\]
sends each $y\in\ims_T[S(k-1)]$ to its unique extension in $S(k)$. Thus $\sigma_k$ extends nodes from level $\lambda(k-1)+1$ to level $\lambda(k)$ in $T$.

\subsection{Boring extensions}

Fix an ordering of the roots of $\mathbf T$ (possibly distinct from the order of the trees in the tuple) and of the immediate successors of each node. Write $<_{\rm lex}$ for the resulting lexicographic order on each level. Nodes at different levels are not comparable by $\lex$. If $x\lex y$, we say that $x$ is to the \emph{left} of $y$ and $y$ to the \emph{right} of $x$. For $x\in T(n)$ and a subset $Y\subseteq T(n)$, write $Y\lex x$ if $y\lex x$ for all $y\in Y$. For an extension map $f$ and a node $x$ on the level of its domain, write $f_{<x}$ for the restriction of $f$ to the nodes to the left of $x$.
\ValidationDetails{\leaninterfaceat{BoringMilliken/ForestRootOrder.lean}{27}{orderedWithRootOrder: coherent lexicographic levels with root order independent of the coordinate order}\leaninterfaceat{BoringMilliken/ForestRootOrder.lean}{43}{orderedWithRootOrder_child_order: local child orders are preserved}}

\begin{definition}
    A \emph{boring extension system} for $\mathbf T$ is a sequence $\mathcal B=\indset{\mathcal B_{k+1}}{k\in\omega}$, where $\mathcal B_{k+1}$ is a nonempty family of basic extension maps $f:X\to T(k+1)$ from subsets $X\subseteq T(k)$, satisfying the following two conditions.
    \begin{enumerate}[label=\textup{(\roman*)}]
        \item\label{it:bd1} If $f\in\B_{k+1}$ and $Y\subseteq \dom(f)$, then $f\restr Y\in\B_{k+1}$.
        \item\label{it:bd2} For every $x\in T(k)$ and every $a\in\B_{k+1}$ with $\dom(a)\lex x$, there is an immediate successor $\Sbor_T(x;a)$ of $x$, such that 
        \[
            f\cup\{(x,\Sbor_T(x;a))\}\in\B_{k+1}
        \]
        for every $f\in\B_{k+1}$ with $x\notin\dom(f)$ and $f_{<x}=a$.
    \end{enumerate}
    We say that the maps in $\B_{k+1}$ are \emph{boring}, and call $\Sbor_T$ a \emph{safe successor operation}.
\end{definition}
\leaninterfaceat{BoringMilliken/OrderedSafety.lean}{68}{OrderedSafety: dependent finite prescriptions, heredity and ordered safety}

By \ref{it:bd1}, $\B_{k+1}$ is nonempty \textiff{} it contains the empty map. Condition~\ref{it:bd2} is called \emph{ordered safety}. We think of $\Sbor_T(x;a)$ as a safe direction in which we can always extend $x$, given that we have already prescribed the extension $a$ to the left of $x$. Note that this safe direction must work for all prescriptions to the right of $x$. 
\ValidationDetails{\leaninterfaceat{BoringMilliken/OrderedSafety.lean}{80}{OrderedSafety.boring_empty: nonempty hereditary systems contain the empty prescription; the converse is immediate}}

Define the \emph{default successor} of $x$ as $\delta_T(x)\coloneqq\Sbor(x;\emptyset)$. We denote by $\delta_T(x,h)$ the extension of $x$ at level $h\ge |x|_T$ obtained by always taking the default successor. 
\ValidationDetails{\leaninterfaceat{BoringMilliken/DefaultSuccessors.lean}{15}{defaultChild: the safe successor for the empty earlier prescription}\leaninterfaceat{BoringMilliken/DefaultSuccessors.lean}{52}{defaultPath: iteration of default successors}}

\begin{example*}
    Condition~\ref{it:bd2} includes the case where $\Sbor(x;f_{<x})$ depends only on $x$, i.e., every node has a universally safe successor (for example, if taking the $\lex$ minimal one is always safe).

    For a more general example, fix a partial order $\prec$ on each level $T(k)$ such that $x\prec y$ implies $x<_{\rm lex}y$. Suppose that the immediate successors of every node at level $k$ are labeled by elements of a finite chain $C_k$, with every label appearing at least once. Writing $\ell(y)$ for the label of $y$, declare a basic extension map $f$ boring \textiff{}
    \[
        x\prec y\implies \ell(f(x))\le\ell(f(y))\quad \text{for all $x,y\in\dom(f)$}.
    \]
    For $x\notin\dom(f)$, let $\Sbor(x;f_{<x})$ be a fixed immediate successor of $x$ with label
    \[
        \max\bigl(
            \xset{\ell(f(y))}{y\in\dom(f),\ y\prec x}
            \cup\{\min C_k\}
        \bigr).
    \]
    This choice depends only on $f_{<x}$ and satisfies ordered safety. Moreover, note that if $x\prec y\prec z$ and $|C_k|\ge 2$, then $y$ has no universally safe successor. Indeed, prescribing the largest label at $x$ forces us to choose the largest label at $y$, while prescribing the least label at $z$ forces us to choose the least label at $y$.
\ValidationDetails{\leaninterfaceat{BoringMilliken/MonotoneSafety.lean}{78}{orderedSafety: monotone-label partial maps satisfy ordered safety}\leaninterfaceat{BoringMilliken/MonotoneSafety.lean}{142}{no_universallySafe_between: a middle node need not have a universally safe successor}}
\end{example*}

An extension map $f:X\to T(h)$, $X\subseteq T(k)$, is \emph{boring} if each of the basic extension maps determined by $f$ is boring. A node $x\in T_i$ is \emph{boring} if the extension map $\rr(T_i)\mapsto x$ is boring, and a tuple $\bar x\in\prod_{i<d}T_i$ is \emph{boring} if the extension map it determines is boring.
\ValidationDetails{\leaninterfaceat{BoringMilliken/ForestTuples.lean}{176}{product_boring_iff_endpoint: the actual product tuple is boring exactly when its root-to-endpoint map is boring}\leaninterfaceat{BoringMilliken/ForestTuples.lean}{163}{productRootEquiv: actual level products correspond to component-preserving root tuples}\leaninterfaceat{BoringMilliken/RootTuples.lean}{55}{boring_prefix: every coordinatewise prefix of a boring tuple is boring}}

The safe successor rule applies to longer maps: for a boring $f:X\to T(h)$ and $x\in T(k)\setminus X$, construct a path from $x$ to level $h$ using~\ref{it:bd2} at each step. The prescribed paths starting to the left of $x$ remain to the left of the current node of this path, and those starting to the right of $x$ remain to the right. Thus the resulting extension of $x$ depends only on $f_{<x}$ and can be adjoined to $f$ while preserving boringness. In particular, it is $\delta_T(x,h)$ if $x\lex X$.

The \emph{safe completion} $\overline f:T(k)\to T(h)$ of a boring $f$ is obtained by adjoining the missing nodes in decreasing lexicographic order (from right to left) using this rule. In particular, we have $\overline f(x)=\delta_T(x,h)$ for all $x\lex \dom(f)$.
\leaninterfaceat{BoringMilliken/ForestEndpoints.lean}{331}{completionMap_boring, completionMap_full, completionMap_agrees: completion of endpoint-defined ambient extension maps}\ValidationDetails{\leaninterfaceat{BoringMilliken/ForestEndpoints.lean}{268}{complete_missing_step: each new path uses only original earlier paths}\leaninterfaceat{BoringMilliken/ForestEndpoints.lean}{282}{complete_left: completion follows the distinguished left path before the domain}}

A few simple observations:
\begin{itemize}
    \item Every identity extension map is boring.\ValidationDetails{\leaninterfaceat{BoringMilliken/ForestComposition.lean}{173}{identityEndpoint_boring: the full identity, with restrictions covered by restrict_boring}}
    \item Restrictions and compositions of boring extension maps are boring.\ValidationDetails{\leaninterfaceat{BoringMilliken/ForestComposition.lean}{69}{compose_boring: composition preserves boringness for endpoint-defined maps}\leaninterfaceat{BoringMilliken/ForestEndpoints.lean}{232}{restrict_boring: restriction preserves boringness}}
    \item If $f$ is boring, then so is its safe completion $\overline f$.
    \item In particular, the full basic extension map defined by $x\mapsto \delta_T(x)$ is always boring since it is the safe completion of the empty map.\ValidationDetails{\leaninterfaceat{BoringMilliken/DefaultSuccessors.lean}{32}{defaultMap_boring: the full default map is boring}\leaninterfaceat{BoringMilliken/DefaultSuccessors.lean}{21}{complete_empty_eq_defaultMap: safe completion of the empty map is the default map}}
    \item If $f$ is boring and $\bar x\subseteq \dom (f)$ is a tuple, then $f[\bar x]$ is boring \textiff{} $\bar x$ is boring.\ValidationDetails{\leaninterfaceat{BoringMilliken/ProductAssembly.lean}{56}{product_endpoint_image_boring_iff: a boring partial endpoint map preserves and reflects product-tuple boringness, with images represented by actual root-indexed paths}\leaninterfaceat{BoringMilliken/ForestTuples.lean}{201}{rootTuple_endpoint_image_boring_iff: endpoint-map preservation and reflection on root-indexed tuples}}
\end{itemize}

\smallskip
\paragraph{\textbf{Boring strong subtrees}}

A strong product subtree is \emph{boring} if each of the extension maps $\sigma_k$ it determines is boring. We denote the set of boring tuples by $\prod^\B_{i<d}T_i$ and the set of boring strong product subtrees of height $n$ by $\str_n^\B(\bt)$. If all basic extension maps are boring, we recover the classical notions.

Given a strictly increasing level function $\lambda:n\to\omega$, we define the \emph{default strong product subtree} of $\bt$ with level function $\lambda$ as the unique strong product subtree $\bs\in\str_n(\bt)$ with extension maps $\sigma_k(x)=\delta_T(x,\lambda(k))$ for every $k<n$. Note that it is always boring.
\leanverifiedat{BoringMilliken/DefaultStrongUniqueness.lean}{105}{defaultStrongProduct_unique: uniqueness of the default strong product on the prescribed infinite level set}\ValidationDetails{\leanverifiedat{BoringMilliken/DefaultStrongUniqueness.lean}{85}{defaultStrongProduct_initialPart_unique: uniqueness of every finite default prefix}\leanverifiedat{BoringMilliken/DefaultStrongUniqueness.lean}{55}{default_root_iff: the ambient root map follows the default paths exactly when the selected root product is the default one}\leanverifiedat{BoringMilliken/DefaultStrongProduct.lean}{57}{defaultStrongProduct_boring: default strong products have jointly boring root and boundary maps}\leanverifiedat{BoringMilliken/DefaultStrongProduct.lean}{46}{defaultStrongProduct_boundary_default: the boundaries follow the original default paths}}

\ValidationDetails{\leaninterfaceat{BoringMilliken/SelectedForestSafety.lean}{127}{selectedStrongEvolution_eq_relabel: the actual selected forest has the induced boring system after relabelling children}}
For $\bs\in\str_\omega^\B(\bt)$ with level function $\lambda$ and extension maps $\indset{\sigma_n}{n\in\omega}$, we define an induced boring extension system $\A=\indset{\A_{n+1}}{n\in\omega}$ as follows. Inherit the $\lex$ orders from $\bt$ and declare a basic extension map in $\bs$ to be boring \textiff{} it is boring as an extension map in $\bt$. For a basic extension map $f:X\to S(n+1)$, $X\subseteq S(n)$, let $f':X\to T(\lambda(n)+1)$ be given by
\[
    f'(y)\coloneqq f(y)\restr(\lambda(n)+1).
\]
Thus $f=\sigma_{n+1}\circ f'$ and, since $\sigma_{n+1}$ is boring, $f$ is boring \textiff{} $f'$ is boring.

For $x\in S(n)$ and a boring prescription $a\in\A_{n+1}$
on nodes to the left of $x$, put
\[
    \Sbor_S(x;a)\coloneqq
    \sigma_{n+1}\bigl(\Sbor_T(x;a')\bigr).
\]
\ValidationDetails{\leaninterfaceat{BoringMilliken/SafeForest.lean}{48}{strongBoundary_safe_endpoint: for one selected-level gap, the induced safe successor is the boundary-map image of the ambient safe successor for the pulled-back prescription}\leaninterfaceat{BoringMilliken/SafeForest.lean}{17}{strongChildSafety_safe: the corresponding successor equivalence}}
This satisfies ordered safety since $(f_{<x})'=(f')_{<x}$.
\ValidationDetails{\leaninterfaceat{BoringMilliken/StrongEvolution.lean}{100}{strongEvolution: induced ordered safety on the selected levels}\leaninterfaceat{BoringMilliken/StrongEvolution.lean}{118}{strongEvolution_boring_iff_selected: the induced prescriptions agree with the actual selected successors}\leaninterfaceat{BoringMilliken/StrongSuccessors.lean}{319}{strongChildOrderIso: selected successors inherit the ambient child order}} In particular, $\delta_S(x)=\sigma_{n+1}(\delta_T(x))$. It is easy to see that for every strong product subtree $\bu\in\str_n(\bs)$ we have
\[
    \bu\in\str_n^\A(\bs)
    \quad\iff\quad
    \bu\in\str_n^\B(\bt).
\]
\leanverifiedat{BoringMilliken/RelativeStrongEquivalence.lean}{95}{composeBoringApprox_range_iff: ambient finite boring approximations contained in a boring strong forest are exactly its induced boring approximations}\ValidationDetails{\leanverifiedat{BoringMilliken/RelativeStrongEquivalence.lean}{111}{composeBoringApproxEquivContained: canonical finite approximation equivalence at every height}\leanverifiedat{BoringMilliken/RelativeStrongEquivalence.lean}{118}{composeBoringPointEquivContained: canonical equivalence for infinite points}\leanverifiedat{BoringMilliken/StrongBoundaryReflection.lean}{71}{composeStrong_boundary_boring_reflect: joint boundary boringness reflects into the actual selected forest}\leanverifiedat{BoringMilliken/StrongVectorFactor.lean}{13}{exists_composeVector_eq: geometric factorization without further thinning}}
Hence there is no danger in writing $\prod^\B_{i<d}S_i$ and $\str_\omega^\B(\bs)$ instead of $\prod^\A_{i<d}S_i$ and $\str_\omega^\A(\bs)$, respectively.

Our main result is the following. 

\begin{theorem}[Halpern--L\"auchli for boring extensions]\label{thm:boring-hl}
    Let $0<d<\omega$ and let $\bt=(T_i)_{i<d}$ be a sequence of pruned trees with a boring extension system $\mathcal B$. Then for every finite coloring of $\prod^{\mathcal B}_{i<d}T_i$ there is $\mathbf S\in \str^\mathcal B_\omega(\mathbf T)$ such that $\prod^{\mathcal B}_{i<d}S_i$ is monochromatic.
\end{theorem}
\leanverifiedat{BoringMilliken/BoringHalpernLauchli.lean}{39}{productStrong_positive: boring Halpern--L\"auchli holds in every positive finite dimension in the actual ordered-forest interface}\ValidationDetails{\leanverifiedat{BoringMilliken/BoringHalpernLauchli.lean}{16}{productSomewhereDense_positive: SD in all positive dimensions uniformly over finite colour types}\leanverifiedat{BoringMilliken/BoringHalpernLauchli.lean}{33}{productDense_positive: DS in all positive dimensions}}

We prove this theorem in Section~\ref{sec:hl}. The standard fusion proof of Milliken's tree theorem from Halpern--L\"auchli then gives the following corollary.

\begin{corollary}[Milliken for boring extensions]\label{cor:milliken}
    Let $0<d,n<\omega$ and let $\mathbf T=(T_0,\dots,T_{d-1})$ be a sequence of pruned trees with a boring extension system $\mathcal B$. Then for every finite coloring of $\str^{\mathcal B}_n(\mathbf T)$ there is $\mathbf S \in \str^\mathcal B_\omega(\mathbf T)$ such that $\str^{\mathcal B}_n(\mathbf S)$ is monochromatic.\leanverifiedat{BoringMilliken/SchemeMilliken.lean}{179}{strongMilliken_global: finite-colour Milliken for all boring strong product approximations}\ValidationDetails{\leanverifiedat{BoringMilliken/IntrinsicFiniteStrong.lean}{222}{boring_approx: intrinsic finite strong product supplies an actual boring approximation}}
\end{corollary}

\subsection{Extension schemes}

The previous corollary is a consequence of a stronger result. Recall that a strong product subtree $\bs\in\str_n(\bt)$ with level function $\lambda$ determines extension maps $\sigma_k$ whose domains for $1\le k<n$ are $\ims_T[S(k-1)]\subseteq T(\lambda(k-1)+1)$. What if we also prescribe how to extend all remaining nodes of $T(\lambda(k-1)+1)$? We prove a version of Milliken's theorem where the color may depend on these additional extensions as well.

\begin{definition}
    An \emph{extension scheme} of $\bt$ of height $0<n\le\omega$ with level function $\lambda:n\to\omega$ is a sequence $\mathbf f=\indset{f_k}{k<n}$ of full extension maps
    \[
        f_k:T(\lambda(k-1)+1)\to T(\lambda(k)),\qquad k<n,
    \]
    where $\lambda$ is strictly increasing and we put $\lambda(-1)\coloneqq -1$ so that $\dom(f_0)=T(0)$. Since $\bf$ uniquely determines $\lambda$, we denote it by $\lambda_\bf$.

    We say that $\bf$ is \emph{boring} if each $f_k$ is boring. We denote the set of all boring extension schemes of $\bt$ of height $n$ by $\es_n^\B(\bt)$.\leaninterfaceat{BoringMilliken/FullScheme.lean}{41}{FullScheme: infinite sequences of actual full boring endpoint maps on the prescribed absolute levels}\ValidationDetails{\leaninterfaceat{BoringMilliken/FullExtensionMap.lean}{18}{FullExtensionMap: full boring maps on the entire source level}\leaninterfaceat{BoringMilliken/FiniteScheme.lean}{13}{FiniteScheme: finite schemes including height zero}}
\end{definition}

Every extension scheme $\bf$ of height $n$ determines a strong product subtree $\bs$ with level function $\lambda_\bf$ as follows. Put $\sigma_0\coloneqq f_0$ and for $1\le k<n$ let $\sigma_k$ be the restriction of $f_k$ to $\ims_T[\range(\sigma_{k-1})]$. The maps $\sigma_k$ are the extension maps of $\bs$, where $S(k)=\range(\sigma_k)$. In particular, if $\bf$ is boring then $\bs$ is boring.\leanverifiedat{BoringMilliken/FullScheme.lean}{99}{projection_boring: an infinite full boring scheme projects to a boring strong product}\ValidationDetails{\leanverifiedat{BoringMilliken/FullScheme.lean}{109}{projection_boundary_agrees: each projected boundary agrees with the full map on its domain}\leanverifiedat{BoringMilliken/FiniteSchemeProjection.lean}{56}{projectionCarrier_approx: projection commutes with finite approximation}}

\begin{definition}
    We call this $\bs$ obtained from $\bf$ the \emph{projection} of $\bf$ and we denote it by $\pi(\bf)$.
\end{definition}

Suppose we want to omit level $i$ of $\bf$, where $i+1<n$. We have to choose how to get from level $\lambda_\bf(i)$ to level $\lambda_\bf(i)+1$. If we choose a basic extension map
\[
    p_i:\range(f_i)\to T(\lambda_\bf(i)+1)
\]
between these levels, we can replace $f_i$ and $f_{i+1}$ by a single full extension map $f_{i+1}\circ p_i\circ f_i$ from $T(\lambda_\bf(i-1)+1)$ to $T(\lambda_\bf(i+1))$. 

For a scheme $\bf$ of finite height, we think of a subscheme of $\bf$ as any scheme $\bg$ that can be obtained from $\bf$ by a finite, possibly empty, sequence of the following operations:
\begin{enumerate}[label=(\roman*)]
    \item omitting an intermediate level $i$ with $i+1<n$ as described above, and
    \item omitting the last level by forgetting the last map (this can be done only if $n>1$),
\end{enumerate}
where $n$ denotes the current height. 
For schemes of infinite height, we define subschemes analogously: 

\begin{definition}
    Let $\bf$ and $\bg$ be extension schemes of $\bt$ of height $n\le\omega$ and $m\le n$, respectively. We say that $\bg$ is a \emph{subscheme} of $\bf$ and write $\bg\preceq \bf$ if there is a strictly increasing map $\mu:m\to n$ such that the following conditions hold for every $k<m$. 
    \begin{enumerate}[label=(\roman*)]
        \item $\lambda_\bg(k)=\lambda_\bf(\mu(k))$. Thus the levels of $\bg$ form a subsequence of those of $\bf$. 
        \item If we put $a=\mu(k-1)+1$ and $b=\mu(k)$, where $\mu(-1)\coloneqq -1$, then there exist basic extension maps
        \[
            p_i:\range(f_i)\to T(\lambda_\bf(i)+1),
            \qquad a\le i<b,
        \]
        such that
        \[
            g_k=f_b\circ(p_{b-1}\circ f_{b-1})\circ\cdots \circ(p_a\circ f_a).
        \]
        If $a=b$, this amounts to saying that $g_k=f_a$. 
     \end{enumerate}
     We define $\es_m^{\B}(\bf)\coloneqq \xset{\bg\in \es_m^\B(\bt)}{\bg\preceq \bf}$.
\end{definition}
\begin{remark}
    This is equivalent to saying that every nonempty finite initial segment of $\bg$ can be obtained from a finite initial segment of $\bf$ by finitely many omissions of levels as described above.
\end{remark}

Clearly, $\preceq$ is a partial order. Moreover, if $\bg\preceq \bf$ and $\bf$ is boring, then $\bg$ is boring \textiff{} all the intermediate basic extension maps $p_i$ can be chosen to be boring. Indeed, if $\bg$ is boring, restrict each $p_i$ to the nodes actually reached by the composition (these restrictions are boring by the definition of $\bg$); then safely complete each such restriction to $\range(f_i)$. Proceed in increasing order of $i$, leaving all paths used by $\bg$ unchanged.\leanverifiedat{BoringMilliken/SchemeCompositionOrder.lean}{245}{rangeSubscheme_iff_rawComposition: for boring full schemes the range order is equivalent to the omitted-level composition order}\ValidationDetails{\leanverifiedat{BoringMilliken/SchemeRangeOrder.lean}{124}{rangeSubscheme_antisymm: antisymmetry of the range order}\leanverifiedat{BoringMilliken/FiniteSchemeComposition.lean}{98}{rangeSubscheme_iff_rawComposition: the same comparison for finite prefixes including height zero}\leanverifiedat{BoringMilliken/SchemeCompositionOrder.lean}{266}{rawComposition_iff_composition: arbitrary basic choices can be replaced by common boring basic choices}}

\begin{theorem}[Milliken for extension schemes]\label{thm:milliken-es}
    Let $0<d,n<\omega$ and let $\bt=(T_0,\dots,T_{d-1})$ be a sequence of pruned trees with a boring extension system $\B$. For every $\mathbf f\in\es_\omega^\B(\bt)$ and every finite coloring of $\es_n^\B(\mathbf f)$ there is $\mathbf g\in\es_\omega^\B(\mathbf f)$ such that $\es_n^\B(\mathbf g)$ is monochromatic.\leanverifiedat{BoringMilliken/SchemeMilliken.lean}{103}{schemeMilliken_relative: literal local finite-colour scheme theorem}\ValidationDetails{\leanverifiedat{BoringMilliken/DirectSchemeMilliken.lean}{143}{schemeMilliken_direct: independent direct height induction via A.4 and protected depth fusion}}
\end{theorem}

The proof of this theorem and the deduction of Corollary~\ref{cor:milliken} are given in Section~\ref{sec:mil}.

\subsection{Ellentuck versions of Milliken's theorem}

We strengthen the preceding finite-height statements to partitions of infinite objects. In the space $\es_\omega^\B(\bt)$ we order schemes by $\bg\preceq\bf$ and put $r_n(\bf)=\bf\restr n$, the sequence of the first $n$ maps of $\bf$. In the space $\str_\omega^\B(\bt)$ we write $\bu\le\bw$ if $\bu\in\str_\omega^\B(\bw)$ and let $r_n(\bw)$ consist of its first $n$ levels. In both cases $r_0(B)=\emptyset$; write $|a|=n$ if $a=r_n(B)$ for some $B$.

For either space $\mathcal R$, with the corresponding order denoted by $\le$, put
\[
    [a,B]\coloneqq\xset{A\in\mathcal R}{A\le B\text{ and }r_{|a|}(A)=a},
    \qquad [n,B]\coloneqq[r_n(B),B].
\]
The nonempty sets $[a,B]$ form a basis for the \emph{Ellentuck topology}. A set $\mathcal X\subseteq\mathcal R$ is \emph{Ramsey} if for every nonempty $[a,B]$ there is $A\in[a,B]$ such that $[a,A]\subseteq\mathcal X$ or $[a,A]\cap\mathcal X=\emptyset$. If we can always achieve the latter, we call $\mathcal X$ \emph{Ramsey null}. We say that $(\mathcal R,\le,r)$ is a \emph{topological Ramsey space} if every set with the Baire property is Ramsey and every meager set is Ramsey null. Here a set is meager if it is a countable union of nowhere dense sets, and has the Baire property if it differs from an open set by a meager set, all in the Ellentuck topology.

\begin{theorem}[Ellentuck version of Milliken for boring strong subtrees]\label{thm:strong-ellentuck}\label{thm:fat-ellentuck}
    Let $0<d<\omega$ and let $\bt=(T_0,\dots,T_{d-1})$ be a sequence of pruned trees with a boring extension system $\B$. Then $\str_\omega^\B(\bt)$, with the order and approximations defined above, is a topological Ramsey space.\leanverifiedat{BoringMilliken/ConcreteEllentuck.lean}{35}{strongEllentuck: topological Ramsey space for the actual boring strong product approximation system}\ValidationDetails{\leanverifiedat{BoringMilliken/ConcreteEllentuck.lean}{46}{strongEllentuck_characterization: full Ellentuck characterization}}
\end{theorem}

\begin{theorem}[Ellentuck version of Milliken for extension schemes]\label{thm:es-ellentuck}
    Let $0<d<\omega$ and let $\bt=(T_0,\dots,T_{d-1})$ be a sequence of pruned trees with a boring extension system $\B$. Then $\es_\omega^\B(\bt)$, with the order and approximations defined above, is a topological Ramsey space.\leanverifiedat{BoringMilliken/ConcreteEllentuck.lean}{18}{schemeEllentuck: topological Ramsey space for the actual full boring scheme approximation system}\ValidationDetails{\leanverifiedat{BoringMilliken/ConcreteEllentuck.lean}{41}{schemeEllentuck_characterization: full Ellentuck characterization}}
\end{theorem}

We prove both statements in Section~\ref{sec:abstract-ellentuck} using Todor\v{c}evi\'c's abstract Ellentuck theorem.

\subsection{Density versions}\label{subsec:intro-density}

In a density version of Theorem~\ref{thm:boring-hl}, we wish to prescribe the color, assuming it occupies a positive fraction of the boring tuples on sufficiently many levels. The example at the beginning of the introduction shows that this need not be possible for general boring extension systems. Take the binary tree with $0$ left and $1$ right, allow each basic map to go right at most once, and color a nonempty word red \textiff{} it ends in~$1$. Every node is boring and exactly half of each positive level is red. Yet no boring strong subtree of height~$2$ can have both level-$1$ nodes red: if its two levels are consecutive, one node ends in~$0$, and otherwise the last basic map would have to go right twice, a contradiction.
\leanverifiedat{BoringMilliken/OneRightCounterexample.lean}{232}{right_density_counterexample: actual binary tree: every node is boring, red has density one half, and no second frontier of a height-two boring strong subtree is entirely red}\ValidationDetails{\leanverifiedat{BoringMilliken/OneRightCounterexample.lean}{192}{right_red_density: exact red mass in the uniform-successor walk on every positive level}\leanverifiedat{BoringMilliken/OneRightCounterexample.lean}{124}{right_no_red_second_level: finite height-two obstruction including consecutive and skipped levels}\leanverifiedat{BoringMilliken/Examples.lean}{46}{oneRight_not_independent: the coupled system is not independent}}

To measure density on trees that need not be regularly branching, consider a random walk down each tree $T_i$ that starts at $\rr(T_i)$ and steps uniformly at random to an immediate successor at each level. Equivalently, we assign weight $w(\rr(T_i))\coloneqq 1$ to the root of each tree, divide the weight $w(x)$ of each node equally among its immediate successors, and assign to each tuple $\bar x=(x_0,\dots,x_{d-1})$ weight $w(\bar x)\coloneqq\prod_{i<d}w(x_i)$. For every $n\in\omega$ and $D_n\subseteq\prod_{i<d}T_i(n)$ we define the \emph{density} of $D_n$ by
\[
    \dens(D_n)\coloneqq\sum_{\bar x\in D_n}w(\bar x).
\]
On any product of cones we start again with weight $1$ at each cone root, which matches conditioning the random walk to pass through those cone roots. On regularly branching trees, $w$ is uniform on each level and $\dens(D_n)$ is simply relative size.\ValidationDetails{\leaninterfaceat{BoringMilliken/DensityForestWalk.lean}{134}{product_walkWeight_eq_prod: actual product walk weights}\leaninterfaceat{BoringMilliken/DensityForestWalk.lean}{149}{product_walkWeight_total: normalized level measures}}

We give a new, self-contained proof of the density Halpern--L\"auchli theorem, valid for pruned trees with bounded branching (not necessarily regularly branching). It works by averaging and amplification of grid counts and gives the following improvement of the general quantitative bounds of Dodos, Kanellopoulos and Tyros~\cite{density-hl-dkt}.

\begin{theorem}[Density Halpern--L\"auchli, refining~{\cite{density-hl-dkk,density-hl-dkt}}]\label{thm:density-hl}
    Let $0<d<\omega$, $1\le b_i<\omega$ for every $i<d$, and $0<\varepsilon\le1$. For every $0<k\le\omega$ there is $N_k\le\omega$, finite for finite $k$ and equal to $\omega$ for $k=\omega$, with the following property.

    Let $\bt=(T_0,\dots,T_{d-1})$ be a sequence of pruned trees such that $|\ims_T(x)|\le b_i$ for every $i<d$ and $x\in T_i$. Let $L\subseteq\omega$ have size at least $N_k$ and let $D_n\subseteq\prod_{i<d}T_i(n)$ satisfy $\dens(D_n)\ge\varepsilon$ for every $n\in L$. Then there is $\bs\in\str_k(\bt)$ with level function $\lambda:k\to L$ such that
    \[
        \prod_{i<d}S_i(j)\subseteq D_{\lambda(j)}\qquad\text{for every }j<k.
    \]
    Concretely, put $\bar b\coloneqq(b_0,\dots,b_{d-1})$ and $b\coloneqq\max_{i<d}b_i$. If $b=1$, we may take $N_k\coloneqq k$ for every finite $k$. Otherwise put $E_1(\bar b)\coloneqq 0$ and
    \[
        E_k(\bar b)\coloneqq\prod_{i<d} b_i^{1+b_i+\cdots+b_i^{k-2}}
        \qquad\text{for }2\le k<\omega.
    \]
    Then for every finite $k$ we may take $N_k\coloneqq\lceil(8/\varepsilon)^{E_k(\bar b)}\rceil$.
\end{theorem}\leanverifiedat{BoringMilliken/DensityInfinite.lean}{107}{infinite_densityHL: infinite density Halpern-Lauchli on actual bounded-branching pruned forests}\ValidationDetails{\leanverifiedat{BoringMilliken/DensityQuantitative.lean}{206}{finite_densityHL_explicit: full quantitative uniform finite theorem with the exact manuscript bound}\leanverifiedat{BoringMilliken/DensityQuantitative.lean}{226}{finite_densityHL_explicit_infinite_levels: finite height on infinite level sets}\leanverifiedat{BoringMilliken/DensityQuantitative.lean}{176}{finite_densityHL_unary: sharp unary bound of k levels}}

For a single $b$-branching tree ($b\ge2$) the infinite statement is due to Bicker and Voigt~\cite[Theorem~2.3]{bicker-voigt}; for products of $b_i$-branching trees it is due to Dodos, Kanellopoulos and Karagiannis~\cite[Theorem~2]{density-hl-dkk}, and the uniform finite statement to Dodos, Kanellopoulos and Tyros~\cite[Theorem~3]{density-hl-dkt}. Here uniformity means that $N_k$ is independent of the positions of the levels in $L$, whereas a compactness argument applied to the infinite theorem only gives a bound depending on the sequence of levels.

When all $d$ trees are $b$-branching with $b\ge2$ and $2\le k<\omega$, the uniform finite density Halpern--L\"auchli number of~\cite{density-hl-dkt} (the least $N_k$ for $b_i$-branching trees) satisfies
\[
    \mathrm{UDHL}(\underbrace{b,\ldots,b}_{d}\mid k,\varepsilon)
    \le \left\lceil(8/\varepsilon)^{b^{d(b^{k-1}-1)/(b-1)}}\right\rceil.
\]
For instance, for $d$ binary trees, $E_2(\bar b)=2^d$ and $E_3(\bar b)=8^d$. For fixed $b,k,\varepsilon$, this elementary upper bound is doubly exponential in $d$, in place of the Ackermann-type dependence on $d$ of the earlier general upper bound~\cite[discussion after Theorem~3]{density-hl-dkt}, and for fixed branching bounds and height it is polynomial in $1/\varepsilon$. In dimension one a linear bound in the height for fixed branching and density was already known~\cite[Section~1.2]{density-hl-dkt}; we do not claim that our bound is optimal in all parameters. Notice also that for finite $k$, Theorem~\ref{thm:density-hl} applies to finite trees of height greater than $\max L$ with no leaves below level $\max L$ and branching at most $b_i$, by prolonging each node on level $\max L$ arbitrarily; when the trees are regularly branching, $\dens(D_n)$ is again relative size.

Our proof also allows us to retain a density estimate in some trees after choosing extensions in the others. A second consequence concerns sets that are dense on just one level.

\begin{corollary}[Strong correlation, refining~{\cite[Theorem~1.5]{density-hl-correlation}}]\label{cor:density-correlation}
    Let $\bt$, $\bar b$, $L$, $\varepsilon$ and $(D_n)_{n\in L}$ be as in Theorem~\ref{thm:density-hl}. Assume $d\ge2$ and put
    $M\coloneqq\prod_{i<d}b_i$, $\gamma\coloneqq\prod_{i<d}b_i!/b_i^{b_i}$ and $\eta\coloneqq(\varepsilon/2)^M/4$.
    Suppose that $|L|\ge\lceil 1/(\gamma\eta)\rceil$. Given a partition of $\{0,\dots,d-1\}$ into two nonempty sets $I$ and $J$, there are $j\in L$ and $\bar x\in D_j$ with the following property.

    For at least $\eta|L|$ levels $n\in L$ if $L$ is finite, and for infinitely many if $L$ is infinite, we have $n>j$ and there are extension maps $f_i:\ims_T(x_i)\to T_i(n)$, $i\in I$, such that the set
    \[
        D'_n\coloneqq\xset{\bar t\in\prod_{i\in J}T_i(n)}
        {(\bar z,\bar t)\in D_n\text{ for every }\bar z\in\prod_{i\in I}f_i[\ims_T(x_i)]}
    \]
    has density at least $\eta$ in the product of cones above every tuple in $\prod_{i\in J}\ims_T(x_i)$.
    Here $(\bar z,\bar t)$ denotes the tuple with coordinates in their original order.
\end{corollary}\leanverifiedat{BoringMilliken/DensityForestCorrelation.lean}{66}{forest_strong_correlation_finite: finite correlation with exact density threshold and level count}\ValidationDetails{\leanverifiedat{BoringMilliken/DensityForestCorrelation.lean}{87}{forest_strong_correlation_infinite: infinite strong correlation at the same density threshold}\leanverifiedat{BoringMilliken/DensityForestCorrelation.lean}{28}{forestCorrelationAt_of_le: actual conditional child-cone probabilities for a common supported fixed array}}

\begin{corollary}[Density on the last level]\label{cor:density-last-level}
    Let $\bt$, $\bar b$, $1\le k<\omega$, $\varepsilon$ and $N_k$ be as in Theorem~\ref{thm:density-hl}. Let $L\subseteq\omega$ be a finite set of size at least $N_k$ and put $n\coloneqq\max L$. If $D\subseteq\prod_{i<d}T_i(n)$ has density at least $\varepsilon$, then there is $\bs\in\str_k(\bt)$ with level function $\lambda:k\to L$ such that $\lambda(k-1)=n$ and $\prod_{i<d}S_i(k-1)\subseteq D$.
\end{corollary}\leanverifiedat{BoringMilliken/DensityLastLevel.lean}{78}{finite_densityHL_last_level: prescribed terminal level at the exact uniform finite bound}

In particular, taking $L=\{0,\dots,n\}$ gives such a subtree whenever $n\ge N_k-1$.

For our density theorem with boring extensions we assume that the allowed choices at distinct nodes do not interfere.

\leaninterfaceat{BoringMilliken/Conditioning.lean}{70}{Independent: finite-level singleton characterization and independent_insert}
\begin{definition}\label{def:independent-boring}
    We call $\B$ \emph{independent} if for every $n\in\omega$, every $X\subseteq T(n)$ and every basic extension map $f:X\to T(n+1)$ we have
    \[
        f\in\B_{n+1} \iff f\restr\{x\}\in\B_{n+1}\text{ for every }x\in X.
    \]
\end{definition}

For every $i<d$ let $P_i$ consist of all boring nodes of $T_i$. Each $P_i$ is pruned (since we can always take the default successor) and closed downwards in $T_i$. For independent $\B$ we have $\prod_{i<d}^\B T_i=\prod_{i<d}P_i$, and we compute densities on boring tuples inside the trees $P_i$. Note that only the boring subtrees $P_i$, rather than the ambient trees $T_i$, need to have bounded branching.\ValidationDetails{\leanverifiedat{BoringMilliken/OrderedIndependentDensity.lean}{40}{goodProductEquiv: exact equivalence of boring product tuples and the pruned good forest}\leanverifiedat{BoringMilliken/IndependentEdges.lean}{67}{kernel: downward closed pruned tree of boring nodes}\leanverifiedat{BoringMilliken/PrunedAmbient.lean}{73}{ambient_level: levels preserved by the pruned subtype}}

\begin{corollary}[Density Halpern--L\"auchli for independent boring extensions]\label{cor:density-boring}
    Let $0<d<\omega$ and let $\bt=(T_0,\dots,T_{d-1})$ be a sequence of pruned trees with an independent boring extension system $\B$. Suppose there are $1\le b_i<\omega$ such that $|\ims_{P_i}(x)|\le b_i$ for every $i<d$ and $x\in P_i$. Let $0<k\le\omega$ and $0<\varepsilon\le1$, and take $N_k$ from Theorem~\ref{thm:density-hl} for $\bar b=(b_0,\dots,b_{d-1})$ and $\varepsilon$. If $L\subseteq\omega$ has size at least $N_k$ and $D_n\subseteq\prod_{i<d}P_i(n)$ satisfies $\dens(D_n)\ge\varepsilon$ for every $n\in L$, then there is $\bs\in\str_k^\B(\bt)$ with level function $\lambda:k\to L$ such that for every $j<k$ every boring tuple at level $j$ of $\bs$ belongs to $D_{\lambda(j)}$.
\end{corollary}\leanverifiedat{BoringMilliken/OrderedIndependentDensity.lean}{97}{finite_ordered_independent_densityHL: finite density HL for independent boring systems at the exact bound}\ValidationDetails{\leanverifiedat{BoringMilliken/OrderedIndependentDensity.lean}{109}{infinite_ordered_independent_densityHL: infinite independent boring density HL}\leanverifiedat{BoringMilliken/OrderedIndependentDensity.lean}{120}{finite_ordered_independent_densityHL_infinite_levels: finite height on infinite level sets}}

For the density counterpart of the Ellentuck statements, fix either $B=\bf\in\es_\omega^\B(\bt)$ or $B=\bw\in\str_\omega^\B(\bt)$ and a finite approximation $a$ with $[a,B]\ne\emptyset$. Let $m$ be its \emph{depth} in $B$: $m=0$ if $a=\emptyset$, and otherwise $\lambda_a(|a|-1)=\lambda_B(m-1)$ (writing $\lambda_a$ and $\lambda_B$ for the level functions of $a$ and $B$). For a finite or infinite refinement $C$ of $B$ of height greater than $m$ which agrees with $B$ on the first $m$ maps (or levels), let $E(a,C)$ denote the set of all boring subschemes (respectively, boring strong product subtrees) of $C$ of height $|a|+1$ beginning with $a$.

The one-level extensions of $a$ inside $B$ are described by a product of cones as follows.
\begin{enumerate}[label=\textup{(\roman*)}]
    \item For $B=\bf$, put $\ell=\lambda_\bf(m-1)$ (with $\lambda_\bf(-1)=-1$) and $X=T(\ell+1)$. The tail $(f_j)_{j\ge m}$, with levels shifted by $\ell+1$, is an extension scheme on the cones $(T_x)_{x\in X}$. Let $\bu=(U_x)_{x\in X}$ be its projection.
    \item For $B=\bw$ and $a=\emptyset$, take $X=T(0)$ and $\bu=\bw$, indexing $W_i$ by $\rr(T_i)$. Otherwise, let $Z$ be the last level of the underlying forest of $a$, put $X=\ims_T[Z]$, and let $\bu=(W_{e(x)})_{x\in X}$, where $e(x)$ is the unique extension of $x$ on level $m$ of $\bw$.
\end{enumerate}
In each case $\bu$ carries the boring extension system induced by $\B$; let $P_x\subseteq U_x$ ($x\in X$) be the pruned subtree of boring nodes of $U_x$. The elements of $E(a,B)$ correspond to the boring tuples $\bar y=(y_x)_{x\in X}$ in the level product of $\bu$: append the map $x\mapsto y_x$ in~(i), and the level $\xset{y_x}{x\in X}$ in~(ii). When $\B$ is independent, these boring tuples form $\prod_{x\in X}P_x$, and we define the density of $\mathcal D\subseteq E(a,B)$ on level $n$ of $\bu$ as the density of the corresponding subset of $\prod_{x\in X}P_x(n)$.\ValidationDetails{\leanverifiedat{BoringMilliken/SchemeDensityContext.lean}{180}{SchemeDensityContext.readoutEquiv: exact bijection between the selected good level products and the actual one-step scheme extensions}\leanverifiedat{BoringMilliken/SchemeDensityContext.lean}{173}{SchemeDensityContext.readout_level: the last level of the scheme approximation is the cut plus the selected relative level}\leanverifiedat{BoringMilliken/SchemeDensityContext.lean}{212}{SchemeDensityContext.eventDensity: walk density of an actual scheme approximation event}\leanverifiedat{BoringMilliken/StrongStepEquiv.lean}{192}{strongStepEquiv: bijection of good boundary-cone tuples and actual finite nonempty-prefix extensions}\leanverifiedat{BoringMilliken/EmptyStrongStepEquiv.lean}{129}{strongRootEquiv: bijection for the empty prefix}\leanverifiedat{BoringMilliken/StrongApproximationDensity.lean}{29}{strongStepDensity: density on finite one-step strong approximations transported by the bijection}\leanverifiedat{BoringMilliken/EmptyStrongApproximationDensity.lean}{15}{strongRootDensity: density on one-level approximations}}

\begin{theorem}[Density version for one-level extensions]\label{thm:fat-density}
    Suppose that $\B$ is independent and that for every $x\in X$ there is $1\le b_x<\omega$ such that $|\ims_{P_x}(z)|\le b_x$ for every $z\in P_x$. Let $0<k\le\omega$ and $0<\varepsilon\le1$, and take $N_k$ from Theorem~\ref{thm:density-hl} for $\bar b_X\coloneqq(b_x)_{x\in X}$ and $\varepsilon$. Let $L\subseteq\omega$ have size at least $N_k$, and suppose that $\mathcal D\subseteq E(a,B)$ has density at least $\varepsilon$ on every level $n\in L$ of $\bu$. Then there is a boring subscheme (respectively, boring strong product subtree) $C$ of $B$ of height $m+k$ agreeing with $B$ on the first $m$ maps (or levels) such that $E(a,C)\subseteq\mathcal D$. Moreover, the $k$ levels of the refined tail, measured as levels of $\bu$, all belong to $L$.
\end{theorem}\leaninterfaceat{BoringMilliken/StrongApproximationDensity.lean}{66}{strongApproximationDensity_finite: finite strong approximation-family theorem at the exact bound in the induced ordered forest}\ValidationDetails{\leanverifiedat{BoringMilliken/SchemeDensityContext.lean}{218}{SchemeDensityContext.finite: finite scheme event theorem at the exact quantitative bound}\leanverifiedat{BoringMilliken/SchemeDensityContext.lean}{234}{SchemeDensityContext.finite_infinite_levels: finite scheme event theorem on infinitely many dense levels}\leanverifiedat{BoringMilliken/SchemeDensityContext.lean}{250}{SchemeDensityContext.infinite: infinite scheme event theorem}\leanverifiedat{BoringMilliken/StrongApproximationDensity.lean}{96}{strongApproximationDensity_infinite: infinite strong approximation-family theorem}\leanverifiedat{BoringMilliken/StrongApproximationDensity.lean}{125}{strongApproximationDensity_finite_infinite_levels: finite strong approximation-family theorem on infinitely many dense levels}\leanverifiedat{BoringMilliken/EmptyStrongApproximationDensity.lean}{45}{strongRootApproximationDensity_finite: empty-prefix finite approximation-family theorem}\leanverifiedat{BoringMilliken/EmptyStrongApproximationDensity.lean}{68}{strongRootApproximationDensity_infinite: empty-prefix infinite approximation-family theorem}\leanverifiedat{BoringMilliken/EmptyStrongApproximationDensity.lean}{90}{strongRootApproximationDensity_finite_infinite_levels: empty-prefix finite approximation-family theorem on infinitely many dense levels}\leanverifiedat{BoringMilliken/RelativeStrongApproximation.lean}{62}{composeBoringApprox_subset_iff: exact finite-carrier containment after composition}}

Section~\ref{sec:density-versions} contains the proofs of the density results. Theorem~\ref{thm:fat-density} may be viewed as a quantitative density version of the pigeonhole axiom (Axiom~A.4) in the abstract Ellentuck theorem.

\section{Proof of Halpern--L\"auchli for boring extensions}\label{sec:hl}

We follow the outline of the proof of Todor\v{c}evi\'c~\cite[Chapter~3 and Section~6.1]{todor} and Unger~\cite{unger}, avoiding mixed products and working only with level products throughout the proof. We proceed by induction on $d$. We will manually prove $d=1$ as a warm-up and use that as our base case, although the induction step can be used to obtain the case $d=1$ for free. 

\subsection{Homogeneous extension maps}

Fix $\mathbf T=(T_0,\dots,T_{d-1})$, a boring extension system $\mathcal B$, and a finite coloring $\chi:\prod^{\mathcal B}_{i<d}T_i\to r$. 

\begin{definition}
    Let $\bar x\in\prod^\B_{i<d}T_i$ and $k>|\bar x|_{\bt}$. We say that a full boring extension map $f:T(k)\to T(h)$ is \emph{$\bar x$-homogeneous in color $c$} if
    \[
        \chi(f[\bar y])=c
    \]
    for every boring tuple $\bar y$ at level $k$ extending $\bar x$.
\end{definition}
\leaninterfaceat{BoringMilliken/ProductColourTransport.lean}{237}{productHomogeneous_iff_root: homogeneity of actual boring products agrees with the root-tuple formulation}\ValidationDetails{\leaninterfaceat{BoringMilliken/ProductColourTransport.lean}{190}{boringProduct_extends_iff_root: componentwise product extension equals root-tuple extension}\leaninterfaceat{BoringMilliken/ProductHomogeneousRestriction.lean}{45}{boringProductImage_endpoint_component: this agreement holds at every tree coordinate}}

Notice that the same definition would make sense if $f$ were defined on any subset $X\subseteq T(k)$ already containing all the extensions $\bar y\ge \bar x$ at level $k$. Requiring $f$ to be full is just for convenience; if it were not, we could take its safe completion $\overline f$.

We use the following simple fact twice. 

\begin{observation}\label{obs:dense-transfer}
    Let $\bs\in \str_\omega^\B(\bt)$ have level function $\lambda$ and let $\bar x$ be a boring tuple in $\bs$ at level $|\bar x|_\bs=n$. Suppose that $f:S(n+1)\to S(h)$ is $\bar x$-homogeneous in color $c$ in $\bs$. Then we can obtain $g: T(\lambda(n)+1)\to T(\lambda(h))$ that is $\bar x$-homogeneous in color $c$ in $\bt$.
\end{observation}
\leaninterfaceat{BoringMilliken/StrongHomogeneousTransfer.lean}{136}{strongEvolution_transfer_of_boringProduct: full ambient homogeneous endpoint map from a selected homogeneous witness}\ValidationDetails{\leaninterfaceat{BoringMilliken/StrongFullLift.lean}{55}{strongEvolution_fullLift_from_boundary: for synchronized strong subtrees with boring boundaries the finite lift composes with the boundary and completes to a full ambient boring map preserving selected endpoints}}
\begin{proof}
    Let $\sigma_{n+1}:\ims_T[S(n)]\to S(n+1)$ be the extension map determined by $\bs$ at level $n+1$. Taking safe completions in $\bt$, define $g$ as the composition
    \[
        \overline  f \circ \overline{\sigma_{n+1}}:T(\lambda(n)+1)\to T(\lambda(h)).
    \]
    It is $\bar x$-homogeneous in color $c$ in $\bt$ because every boring tuple $\bar y\subseteq T(\lambda(n)+1)$ extending $\bar x$ is contained in $\dom(\sigma_{n+1})$. It is thus sent to a boring tuple in $S(n+1)$ and the $\bar x$-homogeneity of $f$ applies.
\end{proof}

\begin{definition}
    We define three statements, all quantified over sequences of pruned trees $\mathbf T=(T_0,\dots,T_{d-1})$ with boring extension systems $\mathcal B$ and finite colorings $\chi$ of $\prod^{\mathcal B}_{i<d}T_i$. 
    \begin{itemize}
        \item[$\sd_d$] For some boring tuple $\bar x$ and some $k>|\bar x|_\bt$, there is a full boring extension map $f:T(k)\to T(h)$ which is $\bar x$-homogeneous in some color.
        \item[$\ds_d$] There is a boring tuple $\bar x$ and a color $c\in r$ such that for every $k>|\bar x|_{\mathbf T}$, there is a full boring extension map $f:T(k)\to T(h)$ which is $\bar x$-homogeneous in color $c$.
        \item[$\sss_d$] There exists $\mathbf S=(S_0,\dots,S_{d-1})\in\str^{\mathcal B}_\omega(\mathbf T)$ such that $\prod^{\mathcal B}_{i<d}S_i$ is monochromatic.
    \end{itemize}
\end{definition}

The strategy of the proof is as follows. We first prove $\sd_1$. We then show that $\sd_d\Rightarrow\ds_d\Rightarrow\sss_d$ and finally use both $\ds_d$ and $\sss_d$ to derive $\sd_{d+1}$.

\begin{lemma}\label{lem:base-case}
    $\sd_1$ holds.
\end{lemma}
\leaninterfaceat{BoringMilliken/DefaultStrongTransfer.lean}{210}{productSomewhereDense_one: the one-dimensional somewhere-dense theorem in the ordered-forest interface}\ValidationDetails{\leaninterfaceat{BoringMilliken/DefaultStrongColours.lean}{172}{exists_boringColor_defaultStrongTree: a default strong subtree has a boring root and colour-preserving default continuations at ambient boring nodes}\leaninterfaceat{BoringMilliken/NestedLevelFusion.lean}{154}{exists_default_vector_levels: nested levels stabilize default-path colour vectors}}
\ValidationDetails{\leaninterfaceat{BoringMilliken/ForestBase.lean}{19}{oneDimensional_product_somewhereDense_of_defaultStep: actual products have a homogeneous map when defaults preserve colour}}
\ValidationDetails{\leaninterfaceat{BoringMilliken/NestedLevelFusion.lean}{88}{exists_nested_levels: nested infinite reservoirs stabilize each finite vector at all later levels}}

\begin{proof}
    Let $T$ be a pruned tree and $\chi$ a coloring of its boring nodes (tuples of length 1). We first find a boring strong subtree $S\in \str_\omega^{\mathcal B}(T)$ with the property that taking default successors does not change the color. More precisely, we have $\chi(x)=\chi(\delta_S(x))$ for all boring $x\in S$.

    Start at the root. By the pigeonhole principle, there is an infinite sequence of levels $A\subseteq \omega$ such that the color of $\delta_T(\rr(T),h)$ is the same for all $h\in A$. Let $T_1$ be the default strong subtree of $T$ whose \emph{level sequence} (the range of its level function) is $A$.
    At step $n\ge 1$, we let $x_0,\dots,x_{m-1}$ be the boring nodes of $T_{n}$ at level $n$. Associate with each level $h\ge n$ of $T_{n}$ the color vector 
    \[
    \tau(h)=\bigl(\chi(\delta_{T_{n}}(x_0,h)),\dots,\chi(\delta_{T_{n}}(x_{m-1},h))\bigr).
    \]
    There are only finitely many such vectors, so by the pigeonhole principle, there is an infinite set $A_n\subseteq \omega$ of levels $h\ge n$ on which $\tau$ is constant. Let $T_{n+1}$ be the default subtree of $T_{n}$ with level sequence $\{0,\dots,n-1\}\cup A_n$.
    We let $S$ be the limit of this process, which exists because we freeze longer and longer initial segments of the trees. Formally $S(n)=T_{n+1}(n)$ for every $n\in \omega$. By construction, $S$ has the desired property.
    
    Let $x\in S$ be a boring node minimizing the size of the set $C(x)\coloneqq \xset{\chi(z)}{\text{$z\in S_x$ is boring}}$ and put $n\coloneqq |x|_S$. Hence, each boring $y\ge x$ has $C(y)=C(x)$.
\ValidationDetails{\leaninterfaceat{BoringMilliken/BoringNodeColours.lean}{63}{exists_stable_boringNode_any: the reachable-colour set stabilizes above an actual boring node in a one-coordinate ambient forest}\leaninterfaceat{BoringMilliken/StableColours.lean}{35}{exists_stable_upperColours: the general finite-colour preorder argument}\leaninterfaceat{BoringMilliken/StableColours.lean}{50}{stable_colour_reachable: every stable colour remains reachable above each extension}}
 Fix any color $c\in C(x)$. Working in $S$, we construct a full boring extension map $f:S(n+1)\to S(h)$ which is $x$-homogeneous in $c$. By Observation~\ref{obs:dense-transfer}, this is sufficient to prove the claim.

    Enumerate the boring immediate successors $y_0<_{\rm lex}\cdots<_{\rm lex}y_{m-1}$ of $x$. At step $i$ let $y_i'$ be the current image of $y_i$ under the extension map constructed so far. Since $C(y_i')=C(x)$, we can extend $y_i'$ to a boring node of color $c$. Extend the previously treated images by default successor (they lie to the left of $y_i'$), and complete this boring map arbitrarily. They retain color $c$ by the choice of $S$. Composing these maps yields the desired full map from $S(n+1)$.
\ValidationDetails{\leaninterfaceat{BoringMilliken/FinitePriority.lean}{19}{complete_single_path: completing a prescribed boring path uses defaults strictly to its left}\leaninterfaceat{BoringMilliken/FinitePriority.lean}{45}{finite_priority: process all selected nodes in order without losing earlier good images}}
\end{proof}

\begin{remark}
    The same two ideas, stabilizing colors along default extensions and treating the immediate successors $y_i$ one at a time to build a homogeneous boring extension map, where all previously treated nodes continue with default successors, will be reused in the induction step.
\end{remark}

\begin{lemma}\label{lem:sd-ds}
    $\sd_d$ implies $\ds_d$ for all $d$.
\end{lemma}
\leaninterfaceat{BoringMilliken/CompressedOriginalHomogeneous.lean}{194}{productSomewhereDense_implies_dense: SD implies DS in the ordered-forest interface}\ValidationDetails{\leaninterfaceat{BoringMilliken/HLDiagonal.lean}{51}{schedule_dominates: the next retained level is at least every earlier failure bound}\leaninterfaceat{BoringMilliken/DefaultForest.lean}{73}{thin_defaultChild: this equality holds on actual retained forest levels}}
\begin{proof}
    Fix $\bt,\B$ and let $\chi:\prod^{\mathcal B}_{i<d}T_i\to r$ be a coloring of boring tuples. It suffices to find a boring tuple $\bar x$ for which there are $\bar x$-homogeneous full boring extension maps $f_k:T(k)\to T(h_k)$ for arbitrarily large $k$. Indeed, by the pigeonhole principle, infinitely many of these maps will be homogeneous in the same color, and for $|\bar x|_{\bt}<\ell\le k$ we may define $g:T(\ell)\to T(h_k)$ by sending $z\mapsto f_k(\delta_T(z,k))$.
\ValidationDetails{\leaninterfaceat{BoringMilliken/ProductHomogeneousRestriction.lean}{64}{productEndpoint_homogeneous_restrict_default: the full boring endpoint map follows default paths then the original map and preserves product homogeneity}\leaninterfaceat{BoringMilliken/ProductHomogeneousRestriction.lean}{126}{productEndpoint_cofinal_homogeneous_one_colour: cofinal witnesses yield one color at every source level above the same base}}
    
    Suppose for contradiction that $\ds_d$ fails for this coloring. Then for every $\bar x \in \prod^{\mathcal B}_{i<d}T_i$ there is $k_{\bar x}>|\bar x|_\bt$ such that for all $k\ge k_{\bar x}$ no $\bar x$-homogeneous boring extension map with domain $T(k)$ exists.
\ValidationDetails{\leaninterfaceat{BoringMilliken/ProductFailureSchedule.lean}{72}{productFailureBound_spec: every boring product has a strictly later absolute bound beyond which no full homogeneous endpoint map exists}}
    
    Put $\ell_0=0$ and recursively define $\ell_{n+1}\coloneqq \max\xset{k_{\bar x}}{\text{$\bar x$ is boring and }|\bar x|_{\mathbf T}\le \ell_n}$.
\ValidationDetails{\leaninterfaceat{BoringMilliken/ProductFailureSchedule.lean}{129}{productFailureLevels_succ_eq_boundUpTo: the next level is the maximum of the earlier failure bounds}\leaninterfaceat{BoringMilliken/ProductFailureSchedule.lean}{164}{productFailureSchedule_of_notDense: the strictly increasing sequence rules out later homogeneous maps above earlier retained bases}}
    The sequence is strictly increasing since there is a boring tuple at every level. Define subtrees $S_i\coloneqq \bigcup_{n\in\omega}T_i(\ell_n)$ and put $\bs=(S_0,\dots,S_{d-1})$. Thus $S(n)=T(\ell_n)$.

    Declare a basic extension map in $S$ to be boring \textiff{} it is boring as an extension map in $\bt$ according to $\B$. By the safe successor rule for longer maps, condition~\ref{it:bd2} holds in $\bs$ and $\delta_S(x)=\delta_T(x,\ell_{n+1})$.
    This defines a boring extension system $\A$ on $\bs$ with the property that a tuple in $\bs$ is boring \textiff{} it is boring in $\bt$. We show that $\sd_d$ fails for $\bs$ with $\mathcal A$, arriving at a contradiction.
\ValidationDetails{\leaninterfaceat{BoringMilliken/CompressedForest.lean}{304}{compressedBoring_iff_endpoint: compressed boringness agrees with original endpoint boringness}\leaninterfaceat{BoringMilliken/CompressedForestBoring.lean}{93}{originalCompressedBoringProductEquiv: boring products correspond at retained levels}}
\ValidationDetails{\leaninterfaceat{BoringMilliken/CompressedOriginalHomogeneous.lean}{96}{compressedOriginal_productHasHomogeneous: full product witnesses lift to the original forest with the same base and colour}}
    
    Apply $\sd_d$ to $\A$ and the restriction of $\chi$ to $S$. We obtain $\bar x\in \prod^{\mathcal A}_{i<d}S_i$ and an $\bar x$-homogeneous boring extension map $f:S(k)\to S(h)$ with $k>|\bar x|_{\bs}$. By the choice of $\A$ and since $S(k)=T(\ell_k)$ and $S(h)=T(\ell_h)$, the same map is full, boring, and $\bar x$-homogeneous in $\bt$. But  $|\bar x|_{\bt}\le \ell_{k-1}$, so $\ell _k\ge k_{\bar x}$, a contradiction. 
\end{proof}

\begin{lemma}\label{lem:ds-ss}
    $\ds_d$ implies $\sss_d$ for all $d$.
\end{lemma}
\leaninterfaceat{BoringMilliken/DenseImpliesStrong.lean}{76}{productDenseStatement_implies_strong: DS implies SS for actual boring products}\ValidationDetails{\leaninterfaceat{BoringMilliken/DenseImpliesStrong.lean}{15}{denseStrongProduct_monochromatic: all actual boring products in the generated subtrees have the common colour}}
\begin{proof}
    Fix a coloring $\chi:\prod^{\mathcal B}_{i<d}T_i\to r$. Let a boring tuple $\bar x$ witness $\ds_d$ for color $c$. Put $k_0\coloneqq |\bar x|_{\mathbf T}+1$. Given $k_n$, choose a full boring extension map $f_n:T(k_n)\to T(h_n)$ which is $\bar x$-homogeneous in color $c$ and put $k_{n+1}=h_n+1$.

    We define a boring strong product subtree $\mathbf S=(S_0,\dots,S_{d-1})\in\str^{\mathcal B}_\omega(\mathbf T)$ with level function $\lambda:n\mapsto h_n$.
    Put $r(S_i)\coloneqq f_0(\delta_T(x_i))$ and for $n\ge 1$ let $S(n)= f_{n}[\ims_T[S(n-1)]]$. The second expression is well-defined since $\ims_T[S(n-1)]\subseteq T(h_{n-1}+1)=T(k_n)=\dom(f_n)$. Because $\bar x$ and the extension maps $f_n$ are boring, $\mathbf S$ is boring as well. Every boring tuple in $S(n)$ has color $c$ since it is equal to $f_n[\bar y]$ for some boring $\bar y\ge \bar x$. Therefore $\prod^{\mathcal B}_{i<d}S_i$ is monochromatic.
\end{proof}

\subsection{A simple refinement construction}\label{sec:refine}

Before proving the last implication, we describe a construction that we will also use in the proof of Theorem~\ref{thm:milliken-es}. Let $\bw$ be a sequence of pruned trees with a boring extension system $\B$ and let $n\in\omega$ and $\emptyset \ne X\subseteq W(n)$. The sequence of cones $(W_x)_{x\in X}$ inherits the boring extension system from $\bw$. (A basic extension map from level $k$ to level $k+1$ of $(W_x)_{x\in X}$ is boring \textiff{} it belongs to $\B_{n+k+1}$ in $\bw$, and we use the same safe successors). Thus a tuple $(y_x)_{x\in X}$ in the product of the cones is boring \textiff{} the extension map from $X$ to $(y_x)_{x\in X}$ given by $x\mapsto y_x$ is boring in $\bw$.\leanverifiedat{BoringMilliken/RootSetEndpointTuples.lean}{65}{rootSetEndpoint_product: boring maps induce actual boring cone tuples}\ValidationDetails{\leanverifiedat{BoringMilliken/RootSetTupleMap.lean}{44}{rootSetProduct_map: every boring cone tuple gives a jointly boring ambient endpoint map}\leanverifiedat{BoringMilliken/RootSetEndpointTuples.lean}{117}{rootSetEndpoint_good_image: exact image of an independent boring endpoint map}\leanverifiedat{BoringMilliken/RootSetTupleMap.lean}{91}{rootSetGood_map: converse exact image for good cone tuples}\leanverifiedat{BoringMilliken/RootSetConeForest.lean}{32}{rootSetConeEmbed_ancestor_iff: exact ancestor relation in the ambient cones}\leanverifiedat{BoringMilliken/RootSetConeForest.lean}{129}{rootSetConeEnum_ambient: exact ambient enumeration of the selected cone nodes}\leanverifiedat{BoringMilliken/RootSetConeForest.lean}{167}{rootSetConeModel_independent: independence is inherited}}

Suppose that the sequence $(V^x)_{x\in X}$ is a boring strong product subtree of height $\omega$ of the sequence of cones $(W_x)_{x\in X}$. Let $\mu:\omega\to\omega$ be the level function of this subtree. For $z\in W(n)\setminus X$, build strong subtrees $V^z$ of $W_z$ with level function $\mu$ by safely completing the prescribed boring maps of $(V^x)_{x\in X}$ at each skipped level. If some of these extra cones lie strictly to the left of all prescribed cones, the subtrees on those cones are the default ones by our choice of completion. Define a strong product subtree $\bw'$ of $\bw$ with level sets
\[
    W'(k)=W(k)\quad\text{for $k<n$},\qquad
    W'(n+k)=\bigcup\xset{V^z(k)}{z\in W(n)}\quad\text{for $k\in\omega$}.
\]
Its level function $\lambda$ in $\bw$ fixes all $k<n$ and satisfies $\lambda(n+k)= n+\mu(k)$ for every $k\in \omega$.

\begin{observation}\label{obs:refine}
    We have $\bw'\in \str_\omega^\B(\bw)$. The extension map $e:W(n)\to W'(n)$ given by $e(z)=\rr(V^z)$ is boring and bijective. For every tuple $\bar z$ at level $n$ of $\bw$, the tuple $e[\bar z]$ is boring in $\bw'$ \textiff{} $\bar z$ is boring in $\bw$.
\end{observation}\leanverifiedat{BoringMilliken/RootSetRefinement.lean}{43}{rootSetRefinementEquiv: actual root extension is a bijection}\ValidationDetails{\leanverifiedat{BoringMilliken/RootSetRefinement.lean}{21}{rootSetRefinementMap_boring: root extension is boring}\leanverifiedat{BoringMilliken/RootSetRefinement.lean}{76}{rootSetRefinementTuple_boring_iff: root extension preserves and reflects boring tuples}\leanverifiedat{BoringMilliken/RootSetRefinement.lean}{81}{rootSetRefinementTuple_ambient: exact ambient tuple map}\leanverifiedat{BoringMilliken/RootSetDensityGraft.lean}{50}{rootSetGraft_boring: actual protected boring refinement}\leanverifiedat{BoringMilliken/RootSetDensityGraft.lean}{56}{rootSetGraft_prefix: the protected prefix is unchanged}\leanverifiedat{BoringMilliken/RootSetDensityGraft.lean}{63}{rootSetGraft_carrier_iff: exact carrier on every prescribed cone}}

We will refer to this construction as the \emph{refinement} of $\bw$ induced by $(V^x)_{x\in X}$ and call $e$ the \emph{root extension map} of the refinement.

\subsection{The induction step}

\begin{lemma}\label{lem:ind-step}
    $\ds_d$ and $\sss_d$ together imply $\sd_{d+1}$ for all $d$.
\end{lemma}
\leaninterfaceat{BoringMilliken/SelectedForestInduction.lean}{130}{productSomewhereDense_succ_of_dense_and_stabilization: DS and default stabilization imply SD in the next dimension; stabilization follows from the lower-dimensional strong theorem}\ValidationDetails{\leaninterfaceat{BoringMilliken/ActualFusionStability.lean}{55}{productDefaultStabilization_of_vectorStrong: the lower-dimensional vector strong theorem yields default stabilization}}
\begin{proof}
    Fix a boring extension system $\B$ on $\mathbf T=(T_0,\dots,T_{d-1},T_{d})$ and a coloring $\chi:\prod^{\mathcal B}_{i\le d}T_i\to r$. For the sake of notational convenience, assume that $T_d$ is the lexicographically first tree. If it is not, simply reindex the trees while preserving the lexicographic order. 
    
    We first find a boring strong product subtree in which the color of a boring tuple is preserved whenever we extend it to a boring tuple, taking only default extensions in the lexicographically first tree. 
    
    \begin{claim}\label{claim:stabilize}
        There is $\mathbf S\in \str_\omega^\mathcal B (\mathbf T)$ such that for all $\bar x\cat t=(x_0,\dots,x_{d-1},t)\in \prod^{\mathcal B}_{i\le d}S_i$, if $\bar y\in \prod_{i< d}S_i$ extends $\bar x$, then
        \begin{equation}\label{eq:claim}
            \chi(\bar y\cat \delta_{S_d}(t,|\bar y|_{\mathbf S}))=\chi(\bar x\cat t),
        \end{equation}
        provided that the tuple on the left-hand side is boring. This happens exactly when the extension from $\bar x$ to $\bar y$ is boring, by ordered safety, since $T_d$ is the lexicographically first tree.
    \end{claim}
    \leaninterfaceat{BoringMilliken/FiniteStabilization.lean}{169}{exists_finite_stabilization_through: finite protected iteration stabilizes every tuple through the frontier under lower-dimensional SS}\ValidationDetails{\leaninterfaceat{BoringMilliken/StabilizationSchedule.lean}{39}{stabilizationSchedule: construct successive actual forests with longer stable prefixes and protected chains between consecutive states}\leaninterfaceat{BoringMilliken/PrioritySlices.lean}{37}{defaultStableColour_iff_tuples: stability for full boring maps is equivalent to stability for arbitrary boring tuple extensions; the full stabilizing subtree is constructed by actual infinite fusion}}

    We prove this claim via a standard fusion argument.
    
   \begin{proof}[Proof of Claim~\ref{claim:stabilize}]
        Suppose $\bw=(W_0,\dots,W_{d-1},W_{d})\in \str_\omega^\mathcal B (\mathbf T)$. Fix $n\in\omega$ and a boring tuple $\bar x\in \prod^\B_{i<d} W_i$ at level $n$ in $W$. Put 
        \[
            I_{\bar x}\coloneqq \xset{t\in W_d(n)}{\bar x\cat t\text{ is boring in } \bw}
        \]
        If $\bar x$ were not boring, then $I_{\bar x}= \emptyset$. On the other hand, if $\bar x$ is boring, then $\delta_{W_d}(\rr(W_d),n)\in I_{\bar x}$. Consider the cones $W_{x_0},\dots,W_{x_{d-1}}$ above $\bar x$ and assign to each boring tuple $\bar y\in \prod_{i<d}^{\B} W_{x_i}$ the color vector
        \[
            \tau(\bar y)\coloneqq \indset{\chi(\bar y\cat \delta_{W_d}(t,|\bar y|_{\bw}))}{t\in I_{\bar x}}.
        \]
        This is a finite coloring of $\prod_{i<d}^{\B} W_{x_i}$. It is well-defined by ordered safety, since we extend $t$ by the default successor and the other coordinates lie to its right (lexicographically).\ValidationDetails{\leaninterfaceat{BoringMilliken/PartialConePrefix.lean}{282}{partialCone_aligned_product_vector_homogeneous: SS-d homogenizes the product-colour vector for aligned boring prefixes}\leaninterfaceat{BoringMilliken/DefaultBeforeFree.lean}{83}{exists_default_branch_colour_vector: one safe completion of jointly boring free paths gives an ambient colour vector for every compatible boring base}\leaninterfaceat{BoringMilliken/DefaultBeforeFree.lean}{62}{default_branch_compatible_family: one completion preserves all selected free paths and defaults for all compatible bases}}

        By $\sss_d$ there is a monochromatic boring strong product subtree $V^{x_0},\dots,V^{x_{d-1}}$. Let $\bw'$ be the refinement of $\bw$ induced by this subtree, choosing the default subtrees on all cones in $W_d$, and let $e$ be its root extension map.\ValidationDetails{\leaninterfaceat{BoringMilliken/PartialConeNewStability.lean}{265}{partialCone_aligned_vector_stabilizes: the same protected strong product makes the aligned tuples stable and keeps all earlier stability; relative to the lower-dimensional strong theorem}\leaninterfaceat{BoringMilliken/PartialConeFullDefaults.lean}{139}{partialConeRefinement_all_default_paths: selected default paths agree with ambient defaults from every selected level}}

        Call a boring tuple $\bar x\cat t$ \emph{stable} in $\bw$ if it satisfies \eqref{eq:claim} with $\bw$ in place of $\bs$. Observe that if $\bar z\cat t$ at level $n$ in $W$ was already stable in $\bw$, then $e[\bar z]\cat e(t)$ is stable in $\bw '$. This is due to the fact that the last tree $W'_d$ is a default subtree of $W_d$.\ValidationDetails{\leaninterfaceat{BoringMilliken/PartialConeStableVector.lean}{52}{partialConeRefinement_preserves_prior_stability: earlier stable tuples at and below the protected level remain stable in the refined product}} If the level of $\bar z\cat t$ in $W$ was less than $n$, then it obviously remains stable. Moreover, by our choice of the coloring $\tau$, the tuple $e[\bar x]\cat e(t)$ is stable in $\bw'$ for every $t\in I_{\bar x}$.\ValidationDetails{\leaninterfaceat{BoringMilliken/PartialConeCoverage.lean}{41}{partialConeRefinement_ambient_vector_coverage: the eligible ambient extension comes from a selected boring free-cone product tuple}}

        We construct a sequence of trees $\bw^0,\bw^1,\dots$ freezing longer and longer stable initial segments, starting with $\bw^0\coloneqq \bt$. We now describe how to obtain $\bw^{n+1}$ from $\bw^n$. Enumerate all boring tuples $\bar x\in \prod_{i<d} W_i^n$ at level $n$ in $W^n$ as $\bar x_0,\dots,\bar x_{m-1}$. (These are exactly the tuples with $I_{\bar x}\ne\emptyset$.) We process this finite list in order.
        \begin{enumerate}[label=(\roman*)]
            \item After having processed $\bar x_0,\dots,\bar x_{i-1}$, we are left with the list $\bar x_i',\dots \bar x_{m-1}'$, where $\bar x_j'\ge \bar x_j$ for all $i\le j<m$.
            \item Perform the above refinement for $\bar x_i'$ and remove it from the list. Let $e$ be the root extension map of this refinement. 
            \item Replace every tuple $\bar x_j'$ still on the list by its image under the root extension map $e$. 
        \end{enumerate}
        By Observation~\ref{obs:refine}, the set $I_{e[\bar x]}$ of compatible last coordinates of $e[\bar x]$ calculated in $\bw '$ is exactly $e[I_{\bar x}]$. Hence after the last refinement all boring tuples at levels $\le n$ are stable. Let $\bw^{n+1}$ be the resulting sequence of trees.\ValidationDetails{\leaninterfaceat{BoringMilliken/FiniteStabilization.lean}{44}{unstableCount_lt: alternative finite termination proof by decreasing the count of unstable full tuples; the inverse root-extension bijection misses a newly stabilized tuple}\leaninterfaceat{BoringMilliken/RefinementTupleComposition.lean}{95}{compositeTupleEquiv: canonical bijection on all boring tuples of the two forests}\leaninterfaceat{BoringMilliken/ActualStabilization.lean}{60}{exists_actual_stabilization: collapse all finite protected steps into one actual boring refinement stable through the frontier, conditional on the lower-dimensional strong theorem}}
        Because the trees freeze longer and longer initial segments, they have a fusion $\bs $ defined by $S(n)=W^{n+1}(n)$ for every $n\in \omega$. It is easy to see that $\bs$ has the required property.\ValidationDetails{\leaninterfaceat{BoringMilliken/ActualFusionStability.lean}{22}{actualFusion_stable: every boring tuple of the actual fusion is stable}\leaninterfaceat{BoringMilliken/FrozenBoundary.lean}{147}{actualFusion_boundary_boring: the joint boundary maps are boring by locality on two frozen levels}\leaninterfaceat{BoringMilliken/ActualFusionStability.lean}{14}{actualFusion_prefixAgreement: every finite prefix agrees with a sufficiently late stage}}
    \end{proof}

    Fix $\mathbf S=(S_0,\dots,S_{d-1},S_{d})$ from Claim~\ref{claim:stabilize}. We call a node $t\in S_d$ \emph{boring} if the extension map sending $\rr(S_d)$ to $t$ is boring. A \emph{boring branch} $b$ in $S_d$ is an infinite chain with one boring node $b(n)\in S_d(n)$ at each level. Write $\mathbf{S'}=(S_0,\dots,S_{d-1})$ for the first $d$ trees and let $S'$ be the underlying forest of $\bs'$. 

    \begin{claim}\label{claim:branches}
        There is a boring tuple $\bar x^*\cat t^*\in\prod^\B_{i\le d}S_i$ and a color $c^*\in r$ such that for every boring $s>t^*$ in $S_d$, say $s\in S_d(k)$, there is a boring extension map $g:S(k)\to S(h)$ such that
        \[
            g(t)=\delta_{S_d}(t,h)\quad\text{for all }t\in S_d(k),\ t<_{\rm lex}s
        \]
        and $\chi(g[\bar y\cat s])=c^*$ for every boring $\bar y\cat s\ge\bar x^*\cat t^*$.
    \end{claim}
    \leaninterfaceat{BoringMilliken/BranchSliceForest.lean}{116}{branchProductClaim_of_productDense: branch claim for actual boring products and full endpoint maps, using lower-dimensional DS}\ValidationDetails{\leaninterfaceat{BoringMilliken/BranchTaskDiagonal.lean}{120}{exists_fair_limit: fair processing and fusion of the boring branch}\leaninterfaceat{BoringMilliken/BranchTupleMaps.lean}{238}{branchProduct_dense_ambient_slices: conditioned dense witnesses give full ambient homogeneous maps on the branch slice}}
    \begin{proof}[Proof of Claim~\ref{claim:branches}]
        \ValidationDetails{\leaninterfaceat{BoringMilliken/BranchConditionedPaths.lean}{151}{exists_full_ambient_with_branch_and_defaults: complete conditioned paths preserving the branch and earlier defaults}\leaninterfaceat{BoringMilliken/RootBranchConditioning.lean}{61}{branchConditioning: a fixed boring branch induces ordered safety on the roots to its right}}
        
        Suppose that the claim fails. Enumerate all pairs $(\bar x,c)$ consisting of a tuple in $\bs'$ and a color $c\in r$ as $(\bar x_i,c_i)_{i<\omega}$, in such a way that if $i<j$ then $|\bar x_i|_{\bs'}\le |\bar x_j|_{\bs'}$. Since each level contributes at least one pair, $|\bar x_i|_{\bs'}\le i$. We construct an infinite strictly increasing sequence $t_0<t_1<\cdots$ of boring nodes $t_i\in S_d$. Such a sequence determines a unique boring branch $b$ of $S_d$. Let $t_0$ be the root of $S_d$. 

        Having defined $t_i$, put $k_i\coloneqq |t_i|_{S_d}$ and process $(\bar x_i,c_i)$. Since $k_i\ge i\ge |\bar x_i|_{\bs'}$, look for an extension $\bar x$ of $\bar x_i$ at level $k_i$ such that $\bar x\cat t_i$ is boring. If none exists, put $t_{i+1}\coloneqq \delta_{S_d}(t_i)$. Otherwise choose such an extension $\bar x$ and a boring $s>t_i$ witnessing the failure of the claim for $\bar x\cat t_i$ and $c_i$. Define $t_{i+1}$ as this $s$.

        Let $b$ be the branch determined by this sequence. Define a boring extension system $\A^b$ for $\bs'$ by declaring a basic extension map $f:X\to S'(k+1)$, $X\subseteq S'(k)$ boring \textiff{} $f\cup \{ (b(k),b(k+1)) \}$ is boring in $\bs$. The conditioned system $\A^b$ satisfies~\ref{it:bd2}: use $\Sbor(x;f_{<x}\cup\{(b(k),b(k+1))\})$, since $b(k)$ lies to the left of all nodes of $S'(k)$. We see that an extension map $f$ from level $k$ to level $h$ in $\bs'$ is $\A^b$-boring \textiff{} $f\cup \{(b(k),b(h))\}$ is boring in $\bs$. This allows us to define a coloring $\chi^b:\prod_{i<d}^{\A^b}S_i\to r$ by 
        \[
           \chi^b(\bar x)\coloneqq \chi(\bar x\cat b(|\bar x|_{\bs '})).
        \]

        \ValidationDetails{\leaninterfaceat{BoringMilliken/BranchConditionedDense.lean}{74}{branchConditioned_boring_iff_ambient: conditioned boring tuples are exactly the ambient boring tuples after adjoining the branch}\leaninterfaceat{BoringMilliken/ForestWithout.lean}{305}{rightForestEvolution_eq_relabel: the induced evolution is the actual remaining forest, with its ordered safety transported}}
        \ValidationDetails{\leaninterfaceat{BoringMilliken/BranchConditionedDense.lean}{105}{branchProductColour_dense_of_productDense: lower-dimensional DS gives density for the fixed-branch colouring}}
        Invoking $\ds_d$ for $\bs',\A^b$ and $\chi^b$ yields an $\A^b$-boring tuple $\bar x_b$ and a color $c_b\in r$. Consider the stage $j$ at which we processed $(\bar x_b,c_b)=(\bar x_j,c_j)$. By taking default successors in $\A^b$ there is an $\A^b$-boring continuation of $\bar x_b$ to level $k_j$, compatible with $t_j=b(k_j)$. Thus at stage $j$ we chose a compatible extension $\bar x$ of $\bar x_b$ and $t_{j+1}$ witnessing the failure of the claim for $\bar x\cat t_j$ and $c_b$.

        Put $k\coloneqq |t_{j+1}|_{S_d}$. Since $k>k_j$, by $\ds_d$ we obtain a full $\A^b$-boring extension map $f:S'(k)\to S'(h)$ which is $\bar x_b$-homogeneous in color $c_b$ for $\chi^b$. As $t_{j+1}=b(k)$, the map $f\cup\{(t_{j+1},b(h))\}$ is boring in $\bs$. Let $g$ be its safe completion. In particular, $g$ extends the nodes of $S_d(k)$ to the left of $t_{j+1}$ by default successors. For every boring $\bar y\cat t_{j+1}\ge\bar x\cat t_j$ we have that $\bar y$ is $\A^b$-boring and $\bar y\ge\bar x\ge\bar x_b$. Hence
        \[
            \chi(g[\bar y\cat t_{j+1}])=\chi(f[\bar y]\cat b(h))=\chi^b(f[\bar y])=c_b,
        \]
        contradicting our choice of $t_{j+1}$.
    \end{proof}

    \ValidationDetails{\leaninterfaceat{BoringMilliken/SelectedForestInduction.lean}{54}{strongProduct_oneLevel_of_dense_and_defaultStable: lower-dimensional DS and a default-stable boring strong product give a homogeneous ambient endpoint map; the stable product is constructed by actual fusion}\leaninterfaceat{BoringMilliken/PrioritySlices.lean}{126}{prioritySliceGood_extend: default paths preserve all previously homogeneous boring tuple slices}\leaninterfaceat{BoringMilliken/PriorityStates.lean}{66}{finite_priority_on_states: process requirements depending on the entire accumulated boring map in order}}
    We now finish the proof of Lemma~\ref{lem:ind-step}. Fix a boring tuple $\bar x^*\cat t^*$ and a color $c^*\in r$ as in Claim~\ref{claim:branches}. Put $n\coloneqq |\bar x^*\cat t^*|_{\bs}$. 
    Let $t_0<_{\rm lex}t_1<_{\rm lex}\cdots<_{\rm lex}t_{m-1}$ be the boring immediate successors of $t^*$ in $S_d$. Note that the remaining immediate successors cannot be in any boring tuple.
   
    Starting with $k_0\coloneqq n+1$ and $f_0\coloneqq \operatorname{id}_{S(k_0)}$, we construct full boring extension maps $f_i:S(n+1)\to S(k_i)$ for $i\le m$.
    The final one, $f_m:S(n+1)\to S(k_m)$, will be $(\bar x^*\cat t^*)$-homogeneous in color $c^*$ in $\bs$. By Observation~\ref{obs:dense-transfer}, this is enough to finish the proof.

    Given $f_i:S(n+1)\to S(k_i)$ with $i<m$, apply Claim~\ref{claim:branches} to the boring node $s=f_i(t_i)>t^*$. We obtain a full boring extension map $g_i:S(k_i)\to S(k_{i+1})$ that extends all nodes of $S_d(k_i)$ lexicographically before $f_i(t_i)$ by default successors. Define $f_{i+1}\coloneqq g_i\circ f_i$. For every boring $\bar y\cat t_i\ge\bar x^*\cat t^*$ at level $n+1$, Claim~\ref{claim:branches} gives
    \[
    \chi(f_{i+1}[\bar y\cat t_i])=\chi(g_i[f_i[\bar y]\cat s])=c^*.
    \]
    By Claim~\ref{claim:stabilize}, this color is preserved at every subsequent step because $f_j(t_i)<_{\rm lex}f_j(t_j)$ for $i<j<m$ and hence the previously treated paths continue by default successors. More precisely, we have $f_{j+1}(t_i)=g_j(f_j(t_i))=\delta_{S_d}(f_j(t_i),k_{j+1})$. Hence $f_m$ is $(\bar x^*\cat t^*)$-homogeneous in color $c^*$ in $\bs$.
\end{proof}

\begin{remark}
    We could also deduce $\sd_1$ directly from the proof of Lemma~\ref{lem:ind-step}. Indeed, fix a pruned tree $T$ with a boring extension system $\B$ and a coloring $\chi$ of its boring nodes. Consider $\bt\coloneqq(P,T)$, where $P$ consists of a single infinite branch and is lexicographically after $T$. Declare a basic extension map in $\bt$ to be boring \textiff{} its restriction to $T$ is boring, and put $\widehat\chi(p,t)\coloneqq\chi(t)$.

    Since every infinite strong subtree of $P$ is again only a single branch, all instances of $\sss_1$ and $\ds_1$ used in the proof of Lemma~\ref{lem:ind-step} follow from the pigeonhole principle. Thus the same proof gives $\sd_2$ for $\bt$ and $\widehat\chi$. Restricting the resulting extension map to $T$ gives $\sd_1$ for $T$ and $\chi$.
\end{remark}

\begin{proof}[Proof of Theorem~\ref{thm:boring-hl}]
    Lemma~\ref{lem:base-case} gives $\sd_1$. Given $\sd_d$, Lemma~\ref{lem:sd-ds} gives $\ds_d$, and Lemmas~\ref{lem:ds-ss} and~\ref{lem:ind-step} give $\sss_{d}$ and $\sd_{d+1}$, respectively. Thus $\sss_d$ holds for every $0<d<\omega$.
\end{proof}

\section{Proof of Milliken's theorem for extension schemes}\label{sec:mil}

Fix $\bt=(T_0,\dots,T_{d-1})$ and a boring extension system $\B$. We first relate extension schemes to strong product subtrees.

\begin{observation}\label{obs:es-str}
    For every $\bf\in \es_\omega^\B(\bt)$ and $0<n\le \omega$ we have
    \[
        \pi[\es_n^\B(\bf)]=\str_n^\B(\pi(\bf)).
    \]
\end{observation}
\begin{proof}
    If $\bg$ is a boring subscheme of $\bf$ then $\pi(\bg)$ is a boring strong product subtree of $\pi(\bf)$ from the definition of a subscheme.
    Conversely, given $\bu\in\str_n^\B(\pi(\mathbf f))$, we construct a subscheme of $\mathbf f$ by keeping precisely the levels corresponding to the levels of $\bu$. At each omitted level, restrict the basic extension map to the paths prescribed by $\bu$ and safely complete it to the required domain. Its restriction is boring since $\bu$ is boring, and safe completion keeps the prescribed paths unchanged. Thus the projection of the resulting subscheme is $\bu$.\leaninterfaceat{BoringMilliken/FiniteRelativeProjection.lean}{134}{finiteRelativeProjection_iff: both relative projection directions for finite boring strong products}\ValidationDetails{\leaninterfaceat{BoringMilliken/SchemeRelativeCompletion.lean}{83}{relativeCompletion: relative safe completion preserves prescribed endpoints and every crossed ambient range}\leaninterfaceat{BoringMilliken/FiniteRelativeProjection.lean}{155}{relativeProjection_iff: both directions of the relative projection observation in infinite height}\leaninterfaceat{BoringMilliken/IntrinsicFiniteStrong.lean}{181}{realize_initialPart: ordinary realization retains exactly the intrinsic finite carriers}\leaninterfaceat{BoringMilliken/IntrinsicFiniteStrong.lean}{204}{boring_relative_realized: intrinsic finite boring products are realized relative to the containing scheme}}
\end{proof}

\begin{proof}[Proof of Theorem~\ref{thm:milliken-es}]
    We proceed by induction on $n$. For $n=1$ this is exactly Theorem~\ref{thm:boring-hl}. Indeed, identify an extension scheme of height one with its only map and this map with the tuple of images of the roots. Under this identification, Observation~\ref{obs:es-str} gives $ \es_1^\B(\mathbf f)=\prod^\B_{i<d}S_i$, where $\bs=\pi(\mathbf f)$.\ValidationDetails{\leaninterfaceat{BoringMilliken/FullExtensionMap.lean}{130}{rootProductEquiv: a full boring root map is exactly a boring product tuple}\leaninterfaceat{BoringMilliken/RelativeBoringHL.lean}{145}{productStrong_relative: relative boring Halpern--L\"auchli for a given infinite boring strong product}}
    Apply Theorem~\ref{thm:boring-hl} to $\bs$ and the given coloring. By Observation~\ref{obs:es-str} the resulting boring strong product subtree is of the form $\pi(\mathbf g)$ for some $\mathbf g\in\es_\omega^\B(\mathbf f)$. Thus $\es_1^\B(\mathbf g)$ is monochromatic.

    Suppose that the statement holds for $n$ and fix a coloring $\chi:\es_{n+1}^\B(\mathbf f)\to r$. We first find $\mathbf g\in\es_\omega^\B(\mathbf f)$ such that for every $\mathbf h\in\es_{n+1}^\B(\mathbf g)$ the color of $\mathbf h$ depends only on its first $n$ maps $\mathbf h\restr n\coloneqq \indset{h_k}{k<n}$.

    We construct a sequence of boring extension schemes $\bf^0,\bf^1,\dots$ freezing longer and longer initial segments with this property. Start with $\bf^0\coloneqq \bf$. Given $\mathbf f^m$, write $\mathbf w=\mathbf f^m$ and put
    \[
        \ell=\lambda_{\mathbf w}(m),\qquad X=T(\ell+1),\qquad
        \mathcal A_m=\xset{\mathbf a\in\es_n^\B(\mathbf w)}{\lambda_{\mathbf a}(n-1)=\ell}.
    \]
    The elements of $\mathcal A_m$ are precisely the boring subschemes of $\mathbf w$ of height $n$ whose last level is the $m$-th level of $\mathbf w$. Notice that $\mathcal A_m$ is finite. Consider the sequence of cones $(T_x)_{x\in X}$ with the induced boring extension system (see Section~\ref{sec:refine}). Since $\dom(w_{m+1})=X$, the tail $\mathbf p=\indset{w_{m+1+j}}{j\in\omega}$ is a boring extension scheme of $(T_x)_{x\in X}$ with level function  $j\mapsto\lambda_{\mathbf w}(m+1+j)-(\ell+1)$, since $X$ is level zero in the sequence of cones. 

    For $\mathbf a\in\mathcal A_m$ write $\mathbf a\cat u$ for the sequence obtained by appending the map $u$ to $\mathbf a$. Then
    \begin{equation}\label{eq:es-tail}
        \mathbf a\cat u\in\es_{n+1}^\B(\mathbf w)\iff u\in\es_1^\B(\mathbf p).
    \end{equation}
    Assign to each $u\in\es_1^\B(\mathbf p)$ the color vector
    \[
        \tau(u)\coloneqq \indset{\chi(\mathbf a\cat u)}{\mathbf a\in\mathcal A_m}.
    \]
    This is a finite coloring. By the case $n=1$ there is $\mathbf q\in\es_\omega^\B(\mathbf p)$ such that $\tau$ is constant on $\es_1^\B(\mathbf q)$.
    
    Define $\bf^{m+1}$ as follows. Put $f^{m+1}_i\coloneqq w_i$ for $i\le m$ and $f^{m+1}_{m+1+j}\coloneqq q_j$ for $j\in \omega$.
    Thus $\mathbf f^{m+1}\in\es_\omega^\B(\mathbf w)$ and the first $m+1$ maps remain unchanged. 
    Fix $\mathbf a\in\mathcal A_m$. For every $v\in\es_1^\B(\mathbf q)$, the color of $\mathbf a\cat v$ is the $\mathbf a$-coordinate of the constant value of $\tau$ on $\es_1^\B(\mathbf q)$. Hence, by \eqref{eq:es-tail}, the color of $\bh\in\es_{n+1}^\B(\mathbf f^{m+1})$ with $\bh\restr n\in\mathcal A_m$ depends only on $\bh\restr n$.

    Let $\mathbf g$ be the fusion of this sequence defined by $g_m= f^m_m$ for every $m\in\omega$. Then $\mathbf g\in\es_\omega^\B(\mathbf f^m)$ for every $m$ and $\bg$ has the desired property. Indeed, if we fix $\mathbf a\in\es_n^\B(\mathbf g)$ and let $m$ be such that $\lambda_{\mathbf a}(n-1)=\lambda_{\mathbf g}(m)$, then $\mathbf a\in\mathcal A_m$. Since $\mathbf g\preceq\mathbf f^{m+1}$, all $\mathbf h\in\es_{n+1}^\B(\mathbf g)$ with $\mathbf h\restr n=\mathbf a$ have the same color, which we denote by $\chi'(\mathbf a)$. 

    By the induction hypothesis there is $\mathbf k\in\es_\omega^\B(\mathbf g)$ such that $\es_n^\B(\mathbf k)$ is monochromatic for $\chi'$. Since $\chi(\mathbf h)=\chi'(\mathbf h\restr n)$ for every $\mathbf h\in\es_{n+1}^\B(\mathbf k)$, this finishes the proof.\ValidationDetails{\leaninterfaceat{BoringMilliken/DirectSchemeMilliken.lean}{85}{oneStep_colour_stabilizes: one-step colours stabilized by protected depth fusion}\leaninterfaceat{BoringMilliken/DirectSchemeMilliken.lean}{112}{directFiniteColourApproximation: direct height induction in the reusable approximation system}}
\end{proof}

\begin{proof}[Proof of Corollary~\ref{cor:milliken}]
    Let $\chi:\str_n^\B(\bt)\to r$ be a coloring. Put $f_k=\operatorname{id}_{T(k)}$ for every $k\in\omega$. Then $\mathbf f\in\es_\omega^\B(\bt)$ and $\pi(\mathbf f)=\bt$. Apply Theorem~\ref{thm:milliken-es} to $\mathbf f$ and the coloring $\mathbf h\mapsto\chi(\pi(\mathbf h))$. If $\mathbf g$ is the resulting subscheme, then $\str_n^\B(\pi(\mathbf g))$ is monochromatic for $\chi$ by Observation~\ref{obs:es-str}.
\end{proof}

\section{The abstract Ellentuck theorem}\label{sec:abstract-ellentuck}

We prove Theorems~\ref{thm:es-ellentuck} and~\ref{thm:strong-ellentuck} using Todor\v{c}evi\'c's abstract Ellentuck theorem~\cite[Chapters~4 and~5]{todor}. We verify its axioms directly for extension schemes, where Axiom~A.4 reduces to Theorem~\ref{thm:boring-hl} on a product of cones, and then transfer the result to strong product subtrees via the projection~$\pi$.

\subsection{The axioms}

Following the notation of Todor\v{c}evi\'c~\cite[Chapters~4 and~5]{todor} (where $r$ denotes the approximation map rather than a number of colors), let $\mathcal R$ be a nonempty set, $\le$ a quasi-order on $\mathcal R$ and $r:\mathcal R\times\omega\to\mathcal{AR}$ a surjective map. For each $A\in\mathcal R$ and $n\in\omega$ put $r_n(A)\coloneqq r(A,n)$, and call the elements of $\mathcal{AR}_n\coloneqq\xset{r_n(A)}{A\in\mathcal R}$ the \emph{$n$-th approximations}.

\medskip\noindent\textbf{A.1.} Let $A,B\in\mathcal R$. We have $r_0(A)=\emptyset$. If $A\ne B$, then $r_n(A)\ne r_n(B)$ for some $n\in\omega$. If $r_m(A)=r_n(B)$ for some $m,n\in\omega$, then $m=n$ and $r_i(A)=r_i(B)$ for every $i<n$.

For $a\in\mathcal{AR}_n$ put $|a|\coloneqq n$. Write $a\sqsubseteq b$ if there exist $A\in\mathcal R$ and $m\le n$ such that $a=r_m(A)$ and $b=r_n(A)$. For every $a\in\mathcal{AR}$, $B\in\mathcal R$ and $n\in\omega$ put
\[
    [a,B]\coloneqq\xset{A\le B}{r_{|a|}(A)=a},\qquad
    [n,B]\coloneqq[r_n(B),B],\qquad
    r_n[a,B]\coloneqq\xset{r_n(A)}{A\in[a,B]}.
\]

\noindent\textbf{A.2.} There is a quasi-order $\le_{\mathrm{fin}}$ on $\mathcal{AR}$ satisfying the following.
\begin{enumerate}[label=\textup{(\arabic*)}]
    \item For every $b\in\mathcal{AR}$ the set $\xset{a\in\mathcal{AR}}{a\le_{\mathrm{fin}} b}$ is finite.
    \item For all $A,B\in\mathcal R$ we have $A\le B$ \textiff{} for every $n\in\omega$ there is $m\in\omega$ such that $r_n(A)\le_{\mathrm{fin}}r_m(B)$.
    \item For all $a,b,c\in\mathcal{AR}$ with $a\sqsubseteq b\le_{\mathrm{fin}}c$ there is $e\sqsubseteq c$ such that $a\le_{\mathrm{fin}}e$.
\end{enumerate}
Put $\operatorname{depth}_B(a)\coloneqq\min\xset{m\in\omega}{a\le_{\mathrm{fin}}r_m(B)}$, where $\min\emptyset\coloneqq\infty$. In A.3 and A.4 fix any $a\in\mathcal{AR}$ and $B\in\mathcal R$ with $m\coloneqq\operatorname{depth}_B(a)<\infty$.

\medskip\noindent\textbf{A.3.}
\begin{enumerate}[label=\textup{(\arabic*)}]
    \item For every $A\in[m,B]$ we have $[a,A]\ne\emptyset$.
    \item For every $A\le B$ with $[a,A]\ne\emptyset$ there is $C\in[m,B]$ such that $\emptyset\ne[a,C]\subseteq[a,A]$.
\end{enumerate}

\noindent\textbf{A.4.} For every $2$-coloring of $r_{|a|+1}[a,B]$ there is $C\in[m,B]$ such that $r_{|a|+1}[a,C]$ is monochromatic.

\begin{theorem}[Todor\v{c}evi\'c's abstract Ellentuck theorem~{\cite[Theorem~5.4]{todor}}]\label{thm:abstract-ellentuck}
    Suppose that $(\mathcal R,\le,r)$ satisfies A.1--A.4 and that $\mathcal R$ is closed in $\mathcal{AR}^\omega$, identifying $A$ with $(r_n(A))_{n\in\omega}$ and giving $\mathcal{AR}$ the discrete topology. Then $(\mathcal R,\le,r)$ is a topological Ramsey space.
\end{theorem}
\ValidationVerified{https://github.com/janhubicka/lean-ramsey-space-todorcevic/blob/cbe9de967d2b7e404fa9b1e37c5b6d0b941e4474/RamseySpace/AbstractEllentuck.lean\#L50}{abstractEllentuck_textbook: A.1--A.4 and Tychonoff closedness imply the textbook topological Ramsey conclusions}

\subsection{A projection principle}

\ValidationRelative{https://github.com/janhubicka/lean-ramsey-space-todorcevic/blob/cbe9de967d2b7e404fa9b1e37c5b6d0b941e4474/RamseySpace/ApproximationProjection.lean\#L78}{NeighborhoodProjection.topologicalRamseySpace: level-indexed approximation systems under exact image and lift hypotheses}
\begin{lemma}\label{lem:ramsey-projection}
    Let $\mathcal R$ and $\mathcal S$ be spaces with quasi-orders and approximation maps satisfying A.1, and give both spaces their Ellentuck topologies. Suppose a map $\pi:\mathcal R\to\mathcal S$ commutes with the approximations (with $\pi(a)$ denoting the induced map on finite approximations), and that
    \begin{enumerate}[label=\textup{(\roman*)}]
        \item $\pi([a,B])=[\pi(a),\pi(B)]$ whenever $[a,B]\ne\emptyset$;
        \item every nonempty $[c,D]$ in $\mathcal S$ is of this form, with $\pi(a)=c$ and $\pi(B)=D$.
    \end{enumerate}
    If $\mathcal R$ is a topological Ramsey space, then so is $\mathcal S$.
\end{lemma}
\begin{proof}
    The nonempty basic neighborhoods form a basis, since any point in the intersection of two such neighborhoods has a neighborhood obtained by taking the longer of its two initial segments and refining to that point. By (i), $\pi$ is open. It is also continuous: if $\pi(X)\in[c,D]$ and $|c|=n$, then the neighborhood $[r_n(X),X]$ maps into $[c,D]$ by (i) and the compatibility with approximations. Property (ii) implies surjectivity.

    Under a continuous open map the preimage of a nowhere dense set is nowhere dense: every nonempty open set has a nonempty open image, which has a nonempty open subset disjoint from the closure of the given set. Consequently preimages preserve meagerness and the Baire property. Given a set $\mathcal X\subseteq\mathcal S$ with the Baire property (respectively, meager) and a nonempty $[c,D]$, lift the latter using (ii), refine $[a,B]$ homogeneously for $\pi^{-1}(\mathcal X)$ (respectively, disjointly from it), and apply (i) to the resulting neighborhood. This proves the claimed Ramsey and Ramsey-null properties.
\end{proof}

\subsection{Topological Ramsey spaces of extension schemes and strong subtrees}

Fix $0<d<\omega$ and a sequence $\bt=(T_0,\dots,T_{d-1})$ of pruned trees with a boring extension system $\B$. For finite schemes set $\mathbf a\le_{\mathrm{fin}}\mathbf b$ if $\mathbf a\preceq\mathbf b$, extending $\preceq$ by placing $\emptyset$ below every scheme (including $\emptyset\preceq\emptyset$). A finite subscheme of an infinite scheme extends to an infinite subscheme by appending all the ambient scheme's maps after its last selected level (and by taking the ambient scheme itself for the empty subscheme). In particular all these finite subschemes are realized approximations. The depth of a nonempty subscheme is one more than the index of its last selected level in the ambient scheme: it is a subscheme of that prefix and of no shorter one. Notice also that for any finite or infinite $\bw\in\str_h^\B(\bt)$ ($0<h\le\omega$) and $0<k\le h$, the definition of $\str_k(\bw)$ makes verbatim sense, and putting $\str_k^\B(\bw)\coloneqq\str_k(\bw)\cap\str_k^\B(\bt)$ makes Observation~\ref{obs:es-str} hold identically for finite-height schemes $\bf\in\es_h^\B(\bt)$ ($0<k\le h\le\omega$) as well.\leaninterfaceat{BoringMilliken/SchemeDepth.lean}{76}{extend_at_depth: exact depth and relative extension of finite schemes in the equivalent composition order}\ValidationDetails{\leaninterfaceat{BoringMilliken/SchemeDepth.lean}{25}{hasDepth_iff_cut: depth is precisely the index of the absolute cut}}

To analyze continuations of a finite prefix, let $\bf$ be a boring extension scheme of (finite or infinite) height $h$, and let $\mathbf a\preceq\bf$ be a finite subscheme of depth $m<\infty$ (with $m<h$), where $j\coloneqq|\mathbf a|$. Put $\ell\coloneqq\lambda_\bf(m-1)$ (so $\ell=-1$ when $\mathbf a=\emptyset$ and $m=0$), ensuring $\lambda_{\mathbf a}(j-1)=\ell$ whenever $\mathbf a\ne\emptyset$. Any map continuing $\mathbf a$ inside $\bf$ starts from level $X\coloneqq T(\ell+1)=\dom(f_m)$, and the available tail of $\bf$ above $\mathbf a$ is the shifted scheme
\[
    \bf/\mathbf a\coloneqq\indset{f_{m+i}}{m+i<h}\in\es_{h-m}^\B((T_x)_{x\in X}).
\]
For any scheme $\mathbf d\in\es_k^\B((T_x)_{x\in X})$ with $0<k\le h-m$, write $\mathbf a\cat\mathbf d$ for $\mathbf a$ followed by the maps of $\mathbf d$. Because the maps of $\bf$ used in forming $\mathbf a$ are precisely $f_0,\dots,f_{m-1}$, any continuation of $\mathbf a$ inside $\bf$ composes maps starting from $f_m$:
\begin{equation}\label{eq:tail}
    \mathbf a\cat\mathbf d\preceq\bf \iff \mathbf d\preceq\bf/\mathbf a.
\end{equation}
In particular, whenever $\mathbf d\preceq\bf/\mathbf a$, concatenating $\mathbf c\coloneqq r_m(\bf)\cat\mathbf d\preceq\bf$ yields a subscheme of height $m+k$ with $r_m(\mathbf c)=r_m(\bf)$ and $\mathbf c/\mathbf a=\mathbf d$.\ValidationDetails{\leaninterfaceat{BoringMilliken/FiniteSchemeTail.lean}{37}{graftFiniteCones_rangeSubscheme_iff: exact finite-height relative tail grafting equivalence}\leaninterfaceat{BoringMilliken/SchemeTailRebase.lean}{128}{graftCones_prefix: grafting keeps the prescribed prefix}\leaninterfaceat{BoringMilliken/SchemeOneStep.lean}{34}{oneStep_iff_tail: exact one-step correspondence in the infinite ambient scheme}\leaninterfaceat{BoringMilliken/SchemeTailRebase.lean}{148}{graftCones_rangeSubscheme: infinite tail grafting comparison}}

As in Section~\ref{subsec:intro-density}, let $E(\mathbf a,\bf)$ denote the set of all boring subschemes of $\bf$ of height $j+1$ beginning with $\mathbf a$, so that $E(\mathbf a,\bf)=r_{j+1}[\mathbf a,\bf]$ when $\bf\in\es_\omega^\B(\bt)$. For a tuple $\bar y=(y_x)_{x\in X}$ in the level product of $(T_x)_{x\in X}$, write $\mathbf a(\bar y)$ for $\mathbf a$ extended by the full map $x\mapsto y_x$. Since a height-$1$ scheme on $(T_x)_{x\in X}$ is determined by its projection, \eqref{eq:tail} and Observation~\ref{obs:es-str} (for height $1$) identify $E(\mathbf a,\bf)$ with the boring tuples of the projected tail cones:
\begin{equation}\label{eq:next}
    E(\mathbf a,\bf)=\xset{\mathbf a(\bar y)}{\bar y\in\prod_{x\in X}^\B U_x},
    \qquad\text{where }\bu=(U_x)_{x\in X}\coloneqq\pi(\bf/\mathbf a).
\end{equation}
Moreover, for every $0<k\le h-m$ and every $\bv\in\str_k^\B(\bu)$, Observation~\ref{obs:es-str} provides $\mathbf d\in\es_k^\B(\bf/\mathbf a)$ with $\pi(\mathbf d)=\bv$, so $\mathbf c\coloneqq r_m(\bf)\cat\mathbf d\preceq\bf$ has height $m+k$ and satisfies
\begin{equation}\label{eq:tail-refinement}
    r_m(\mathbf c)=r_m(\bf)\qquad\text{and}\qquad \pi(\mathbf c/\mathbf a)=\bv.
\end{equation}

\begin{proof}[Proof of Theorems~\ref{thm:es-ellentuck} and~\ref{thm:strong-ellentuck}]
    We first verify the hypotheses of Theorem~\ref{thm:abstract-ellentuck} for $\es_\omega^\B(\bt)$. Axiom~A.1 holds by definition, and if $\mathbf a_n\in\mathcal{AR}_n$ satisfies $\mathbf a_n\sqsubseteq\mathbf a_{n+1}$ for all $n\in\omega$, then collecting their maps gives an element of $\es_\omega^\B(\bt)$, proving closedness. For A.2(1), each finite scheme has only finitely many subschemes because every level of $T$ is finite. For A.2(2), if $\bg\preceq\bf$, then each nonempty $r_n(\bg)$ is a subscheme of $r_m(\bf)$ where $\lambda_\bf(m-1)=\lambda_\bg(n-1)$; conversely, if every $r_n(\bg)$ is a subscheme of some $r_m(\bf)$, the compositions witnessing the individual maps of $\bg$ use disjoint intervals of $\bf$ and combine into $\bg\preceq\bf$ (cf.\ the remark before Observation~\ref{obs:es-str}). For A.2(3), given $\mathbf a\sqsubseteq\mathbf b\preceq\mathbf c$, truncate $\mathbf c$ at the last level of $\mathbf a$ (or take $\emptyset$ if $\mathbf a=\emptyset$).\leanverifiedat{BoringMilliken/SchemeFinitization.lean}{93}{schemeFinitization: all three A.2 clauses for the range order, now proved equivalent to the composition order}\ValidationDetails{\leaninterfaceat{BoringMilliken/SchemeApproximations.lean}{14}{schemeApproximationSystem: A.1 with the actual finite prefixes and range-ancestor order}\leanverifiedat{BoringMilliken/SchemeAmalgamation.lean}{136}{schemeIsMetricallyClosed: the actual upstream metric closedness hypothesis}}

    Fix $\mathbf a$ of depth $m<\infty$ in $\bf\in\es_\omega^\B(\bt)$. For every $\bg\in[m,\bf]$ we have $\operatorname{depth}_\bg(\mathbf a)=m$, so $\mathbf a\cat(\bg/\mathbf a)\in[\mathbf a,\bg]$ by \eqref{eq:tail}, proving A.3(1). If $\bg\preceq\bf$ satisfies $[\mathbf a,\bg]\ne\emptyset$, then $\mathbf a$ has finite depth in $\bg$, so $\mathbf a\cat(\bg/\mathbf a)\preceq\bg\preceq\bf$ and hence $\bg/\mathbf a\preceq\bf/\mathbf a$ by \eqref{eq:tail}; setting $\mathbf c\coloneqq r_m(\bf)\cat(\bg/\mathbf a)\in[m,\bf]$ yields $[\mathbf a,\mathbf c]=[\mathbf a,\bg]$ by \eqref{eq:tail}, proving A.3(2). For A.4, given $\chi:E(\mathbf a,\bf)\to 2$, color $\bar y\in\prod_{x\in X}^\B U_x$ by $\chi(\mathbf a(\bar y))$. Theorem~\ref{thm:boring-hl} provides a monochromatic $\bv\in\str_\omega^\B(\bu)$, and the resulting $\mathbf c\in[m,\bf]$ from \eqref{eq:tail-refinement} (with $k=\omega$) has $E(\mathbf a,\mathbf c)$ monochromatic by \eqref{eq:next}. Thus $\es_\omega^\B(\bt)$ is a topological Ramsey space.\leanverifiedat{BoringMilliken/SchemePigeonhole.lean}{69}{schemePigeonhole: A.4 for the concrete scheme space, using relative boring Halpern--L\"auchli}\ValidationDetails{\leaninterfaceat{BoringMilliken/SchemeAmalgamation.lean}{86}{schemeAmalgamation_refine_eq: the strengthened equality of neighborhoods in A.3(2)}\leanverifiedat{BoringMilliken/SchemePigeonhole.lean}{152}{schemeAbstractRamseySpace: all four axioms assembled in the upstream interface in positive dimension}}

    To deduce the result for $\str_\omega^\B(\bt)$, we verify the hypotheses of Lemma~\ref{lem:ramsey-projection} for the projection $\pi$. Its compatibility with the approximations is immediate from the definition. We first claim that $\pi([\mathbf a,\bf])=[\pi(\mathbf a),\pi(\bf)]$ (putting $\pi(\emptyset)\coloneqq\emptyset$) whenever $[\mathbf a,\bf]\ne\emptyset$. The inclusion $\subseteq$ is immediate from Observation~\ref{obs:es-str}. Conversely, fix $\bs\in[\pi(\mathbf a),\pi(\bf)]$. By Observation~\ref{obs:es-str} choose $\bg\in\es_\omega^\B(\bf)$ with $\pi(\bg)=\bs$. Put $j=|\mathbf a|$. Since $\pi(r_j(\bg))=\pi(\mathbf a)$, the schemes $r_j(\bg)$ and $\mathbf a$ have the same level function. Define $\mathbf c$ by replacing the first $j$ maps of $\bg$ with the maps of $\mathbf a$ and keeping all subsequent maps. This is a boring subscheme of $\bf$: the omitted-map compositions witnessing the replacement prefix and the unchanged tail use disjoint intervals of $\bf$ because the two prefixes have the same last level (or are both empty). The first $j$ levels of $\pi(\mathbf c)$ and $\pi(\bg)$ agree, and all later levels are obtained from them using the same full maps, hence $\pi(\mathbf c)=\bs$. Thus $\mathbf c\in[\mathbf a,\bf]$ is the required lift.

    Moreover, every nonempty $[a,\bw]\subseteq\str_\omega^\B(\bt)$ arises in this way: safely complete each extension map of $\bw$ to obtain $\bf\in\es_\omega^\B(\bt)$ with $\pi(\bf)=\bw$, choose $\bu\in[a,\bw]$, lift $\bu=\pi(\bg)$ with $\bg\in\es_\omega^\B(\bf)$ by Observation~\ref{obs:es-str}, and set $\mathbf a\coloneqq r_{|a|}(\bg)$. The conclusion now follows from Lemma~\ref{lem:ramsey-projection}.\leanverifiedat{BoringMilliken/ConcreteEllentuck.lean}{25}{strongNeighborhoodProjection: the actual projection meets the three upstream neighbourhood conditions}\ValidationDetails{\leaninterfaceat{BoringMilliken/SchemeNeighborhoodLift.lean}{92}{relativeProjection_surjective_with_prefix: lifting with a prescribed finite prefix}\leanverifiedat{BoringMilliken/StrongApproximationProjection.lean}{104}{strongProjection_image_eq: exact image of every nonempty source neighbourhood}\leanverifiedat{BoringMilliken/StrongApproximationProjection.lean}{134}{strongProjection_cover: every nonempty target neighbourhood has a nonempty source lift}}
\end{proof}

\begin{remark}
    Partitioning $[\emptyset,\bf]\subseteq\es_\omega^\B(\bt)$ into finitely many clopen sets according to the color of $r_n(\bg)$ and applying the Ramsey property with $\mathbf a=\emptyset$ to each color class in turn also recovers Theorem~\ref{thm:milliken-es} (since every $\mathbf a\in\es_n^\B(\bg)$ extends to an infinite subscheme in $[\emptyset,\bg]$ by appending the remaining maps of $\bg$).\ValidationDetails{\leanverifiedat{BoringMilliken/SchemeMilliken.lean}{88}{schemeMilliken: alternate abstract combinatorial proof of finite-colour scheme Milliken}\leanverifiedat{BoringMilliken/SchemeMilliken.lean}{46}{finiteColourApproximation: finite-colour conclusion using the abstract Baire theorem}}
\end{remark}

\section{Density versions}\label{sec:density-versions}

We first prove Theorem~\ref{thm:density-hl} and its consequences, without boringness constraints. The results for independent boring extensions then follow from the product-of-cones description of one-level extensions.

\subsection{Counting homogeneous extension maps}

Fix $\bt$, $\bar b=(b_0,\dots,b_{d-1})$, $L$ and $(D_n)_{n\in L}$ as in Theorem~\ref{thm:density-hl}, and put
\[
    D\coloneqq\bigcup_{n\in L}D_n,\qquad
    M\coloneqq\prod_{i<d}b_i,\qquad
    \gamma\coloneqq\prod_{i<d}\frac{b_i!}{b_i^{b_i}}.
\]
For $n\in L$ and a tuple $\bar x$ at level $j<n$, we compare two weighted fractions (probabilities):
\begin{enumerate}[label=\textup{(\roman*)}]
    \item $p_n(\bar x)$, the fraction of level-$n$ tuples extending $\bar x$ that belong to $D_n$ (using the product of the cone weights above $x_0,\dots,x_{d-1}$);\ValidationDetails{\leaninterfaceat{BoringMilliken/DensityConeLaw.lean}{94}{forest_coneProbability_eq_independent: conditional product measure equals the independent coordinate laws}}
    \item $H_n(\bar x)$, the fraction of extension maps $f:\ims_T[\bar x]\to T(n)$ satisfying $\prod_{i<d} f[\ims_T(x_i)]\subseteq D_n$ (using the product of the cone weights above all $y\in\ims_T[\bar x]$).
\end{enumerate}
For $j\ge n$ we put $p_n(\bar x)\coloneqq 0$ and $H_n(\bar x)\coloneqq 0$. If we color $\prod_{i<d}T_i$ by membership in $D$, then $H_n(\bar x)$ is the probability that a random full extension map $T(j+1)\to T(n)$ is $\bar x$-homogeneous in the color of $D$ (in the sense of Section~\ref{sec:hl}, without boringness constraints).

At an individual tuple $\bar x$, $p_n(\bar x)$ can be large while $H_n(\bar x)=0$ if $D_n$ misses the cone above some immediate successor of $\bar x$. Whenever such an imbalance occurs, however, the probability $Q$ that a random $b_0\times\cdots\times b_{d-1}$ grid lies in $D_n$ must increase on average when stepping from $\bar x$ to its immediate successors; telescoping these increases bounds the total loss.

\begin{lemma}\label{lem:grid-amplification}
    For every $n\in L$ we have
    \[
        \sum_{\bar x\in D}w(\bar x)\bigl(p_n(\bar x)^M-H_n(\bar x)\bigr)
        \le \frac{\dens(D_n)}{\gamma}.
    \]
\end{lemma}\leanverifiedat{BoringMilliken/DensityForestAmplification.lean}{38}{forest_grid_amplification: full weighted grid amplification on actual forest levels}\ValidationDetails{\leanverifiedat{BoringMilliken/DensityForestGridDrift.lean}{12}{forestGridProbability_drift: both local drift inequalities on actual child cones}\leanverifiedat{BoringMilliken/DensityBoundedGridDrift.lean}{37}{uniform_mixed_grid_drift: mixed-grid drift with integer branching bounds}\leanverifiedat{BoringMilliken/DensityForestGridLaw.lean}{59}{forestConeWeight_uniform_mixture: exact uniform mixture over every actual child}\leanverifiedat{BoringMilliken/DensityForestGridLaw.lean}{75}{forest_childAverage_eq_uniform: product walk child average equals independent child average}}
\begin{proof}
    Fix $n\in L$. For each tuple $\bar x$ at level $j\le n$, draw independently for every $i<d$ a list of $b_i$ extensions of $x_i$ at level $n$ according to the cone weight in $T_{x_i}$ (allowing repetitions). Call the lists \emph{good} if every tuple formed by choosing one entry from each list belongs to $D_n$, and denote the probability of a good draw by $Q(\bar x)$. On level $n$, $Q(\bar x)$ is simply the indicator of $\bar x\in D_n$.\ValidationDetails{\leaninterfaceat{BoringMilliken/DensityConeGrid.lean}{44}{forestGridProbability_terminal: terminal indicator of the dense event}}

    For $j<n$ we have $Q(\bar x)\ge p_n(\bar x)^M$. Indeed, let $Q_i(\bar x)$ ($i\le d$) be the probability of a good draw when the first $i$ lists have lengths $b_0,\dots,b_{i-1}$ and the remaining lists have length $1$, so $Q_0(\bar x)=p_n(\bar x)$ and $Q_d(\bar x)=Q(\bar x)$. Conditioned on all lists except list $i$, if a single random extension of $x_i$ works with probability $t$, then $b_i$ independent extensions work with probability $t^{b_i}$. By convexity of $t\mapsto t^{b_i}$ we obtain $Q_{i+1}(\bar x)\ge Q_i(\bar x)^{b_i}$, and composing across $i<d$ yields $Q(\bar x)\ge p_n(\bar x)^M$.\ValidationDetails{\leaninterfaceat{BoringMilliken/DensityConeGrid.lean}{18}{forestGridProbability_jensen: Jensen lower bound on actual forest cones}}

    For $j<n$, let $Q'(\bar x)$ be the uniform average of $Q(\bar y)$ over $\bar y\in\prod_{i<d}\ims_T(x_i)$. We claim that
    \begin{equation}\label{eq:mixed-grid}
        Q'(\bar x)-Q(\bar x)\ge0\qquad\text{and}\qquad
        Q'(\bar x)-Q(\bar x)\ge \gamma\bigl(p_n(\bar x)^M-H_n(\bar x)\bigr).
    \end{equation}
    Condition each list entry $\ell<b_i$ on the immediate successor $s_{i,\ell}\in\ims_T(x_i)$ that it extends. Write $Q_s$ for the conditional probability of a good draw under the prescription $s=\indset{s_{i,\ell}}{i<d,\ \ell<b_i}$. If we fix all lists except list $i$, the same extensions of $x_i$ work in every position of list $i$. Thus if a fraction $t_\ell$ of the extensions of $s_{i,\ell}$ works, the AM--GM inequality gives $\prod_{\ell<b_i}t_\ell\le\frac1{b_i}\sum_{\ell<b_i}t_\ell^{b_i}$, where $t_\ell^{b_i}$ is the success probability when $s_{i,\ell}$ is prescribed in every position of list $i$. Averaging over the other lists and repeating for each $i<d$ yields
    \[
        Q_s \le R_s \coloneqq \frac1M\sum_{\bar\ell\in\prod_{i<d}b_i} Q\bigl((s_{i,\ell_i})_{i<d}\bigr).
    \]
    Because the immediate successors of $x_i$ share its weight equally, all prescriptions have equal probability.\ValidationDetails{\leaninterfaceat{BoringMilliken/DensityConeLaw.lean}{64}{coneWeight_child_mixture: uniform mixture of child-cone laws}\leaninterfaceat{BoringMilliken/DensityGridMixture.lean}{88}{gridProbability_uniform_mixture: uniform average of conditional grid probabilities}\leaninterfaceat{BoringMilliken/DensityGridMixture.lean}{112}{uniformAverage_prescription_readout: unrestricted uniform prescription readout}} Averaging $R_s-Q_s\ge 0$ over all prescriptions therefore gives $Q'(\bar x)-Q(\bar x)\ge 0$.

    To prove the second inequality in~\eqref{eq:mixed-grid}, restrict to the family of \emph{surjective} prescriptions $s$, those satisfying $\xset{s_{i,\ell}}{\ell<b_i}=\ims_T(x_i)$ for every $i<d$. Put $k_i\coloneqq|\ims_T(x_i)|\le b_i$. Every successor of $x_i$ appears whenever the first $k_i$ entries of list $i$ are distinct, and $k!/k^k$ is nonincreasing for $k\ge 1$, so surjective prescriptions form a fraction at least $\prod_{i<d}(k_i!/k_i^{k_i})\ge\gamma$ of all prescriptions. Because this restricted family is invariant under permuting $\ims_T(x_i)$ independently for each $i<d$, every tuple $(s_{i,\ell_i})_{i<d}$ is uniformly distributed over $\prod_{i<d}\ims_T(x_i)$ on it, so $R_s$ still averages to $Q'(\bar x)$. On the other hand, keeping one entry per immediate successor in each list shows that $Q_s\le H_n(\bar x)$ for every surjective prescription $s$.\ValidationDetails{\leaninterfaceat{BoringMilliken/DensityPrescriptionCount.lean}{85}{onto_prescription_fraction_lower: product lower bound for the surjective fraction}\leaninterfaceat{BoringMilliken/DensityGridMixture.lean}{128}{onto_prescription_readout_sum: uniform readout on the surjective family}\leaninterfaceat{BoringMilliken/DensityGridRestrict.lean}{36}{gridProbability_surjective: restriction to one entry per successor}} Since $R_s-Q_s\ge 0$ holds everywhere, averaging over all prescriptions gives
    \[
        Q'(\bar x)-Q(\bar x)\ge \gamma\bigl(Q'(\bar x)-H_n(\bar x)\bigr)
        \ge \gamma\bigl(p_n(\bar x)^M-H_n(\bar x)\bigr).
    \]

    Finally, the weighted sum of $Q'(\bar x)$ on level $j$ equals that of $Q(\bar y)$ on level $j+1$, so summing $w(\bar x)(Q'(\bar x)-Q(\bar x))\ge 0$ over all levels $j<n$ telescopes to at most $\dens(D_n)$. Discarding $\bar x\notin D$ and applying~\eqref{eq:mixed-grid} completes the proof.
\end{proof}

\subsection{Choosing the root}

\begin{lemma}\label{lem:dense-extensions}
    Put $\alpha\coloneqq(\varepsilon/2)^M$. If $1\le |L|<\omega$, then there is $\bar x\in D$ such that
    \begin{equation}\label{eq:extension-average}
        \frac1{|L|}\sum_{n\in L}H_n(\bar x)\ge \alpha-\frac{3}{2\gamma|L|}.
    \end{equation}
    Consequently, if $L$ is infinite, there is $\bar x\in D$ such that $H_n(\bar x)\ge\alpha/4$ for infinitely many $n\in L$.
\end{lemma}\leanverifiedat{BoringMilliken/DensityForestAmplification.lean}{105}{forest_dense_extension_average: finite dense-root average on actual forest levels}\ValidationDetails{\leanverifiedat{BoringMilliken/DensityForestSelection.lean}{13}{forest_infinite_dense_extensions: infinite dense-root conclusion at the same threshold}\leanverifiedat{BoringMilliken/DensityGridWitness.lean}{54}{forestExtensionProbability_pos_exists: positive extension probability gives continuations of all immediate successors}}
\begin{proof}
    Suppose first that $1\le R\coloneqq|L|<\omega$. If $\alpha\le 3/(2\gamma R)$, then any $\bar x\in D$ (which is nonempty since $\dens(D_n)\ge\varepsilon>0$) satisfies~\eqref{eq:extension-average}. Assume $\alpha>3/(2\gamma R)$. Since $\varepsilon/2\ge\alpha$ and $\gamma\le 1$, we have $\varepsilon R>3/\gamma\ge 3$, so $s\coloneqq\sum_{n\in L}\dens(D_n)\ge\varepsilon R>1$. Put $n^*\coloneqq\max L$. For a tuple $\bar z\in\prod_{i<d}T_i(n^*)$, let $t(\bar z)$ be the number of $j\in L$ with $\bar z\restr j\in D_j$ (restricting coordinate-wise). Since each tuple has the same weight as the set of all its extensions at level $n^*$, the weighted average of $t$ is $s$. Counting pairs $j<n$ of such levels along $\bar z$ and applying convexity gives
    \[
        \sum_{\bar x\in D}w(\bar x)\sum_{n\in L}p_n(\bar x)
        =\sum_{\bar z\in\prod_{i<d}T_i(n^*)}w(\bar z)\binom{t(\bar z)}2
        \ge\frac{s(s-1)}2.
    \]
    Since the pairs $(\bar x,n)\in D\times L$ have total weight $sR$, the weighted average of $p_n(\bar x)$ is at least $(s-1)/(2R)\ge(\varepsilon/2)(1-1/(\varepsilon R))>0$. Summing Lemma~\ref{lem:grid-amplification} over $n\in L$ and applying convexity of $t\mapsto t^M$ together with Bernoulli's inequality gives
    \[
        \frac1s\sum_{\bar x\in D}w(\bar x)\Bigl(\frac1R\sum_{n\in L}H_n(\bar x)\Bigr)
        \ge \left(\frac{s-1}{2R}\right)^M-\frac1{\gamma R}
        \ge \alpha\Bigl(1-\frac{M}{\varepsilon R}\Bigr)-\frac1{\gamma R}.
    \]
    Since $\varepsilon\le 1$, $M\le 2^{M-1}$ and $\gamma\le 1$, we have $\alpha M/(\varepsilon R)=\varepsilon^{M-1}M/(2^M R)\le 1/(2\gamma R)$. The right-hand side is therefore at least $\alpha-3/(2\gamma R)$, yielding $\bar x\in D$ satisfying~\eqref{eq:extension-average}.

    When $L$ is infinite, if no such $\bar x$ existed, then for each $j\in L$ finiteness of $D_j$ would leave only finitely many $n\in L$ with $H_n(\bar x)\ge\alpha/4$ for some $\bar x\in D_j$. Choosing $\lceil 3/(\gamma\alpha)\rceil$ levels of $L$ in increasing order while avoiding the finitely many bad levels of all earlier choices would give a finite subset on which every $H_n(\bar x)<\alpha/4$ (as $H_n(\bar x)=0$ for $n\le |\bar x|_\bt$), contradicting~\eqref{eq:extension-average}.
\end{proof}

We iterate Lemma~\ref{lem:dense-extensions} by splitting into cones above the immediate successors of the chosen root tuple. Given $j\in L$ and $\bar x\in D_j$, put
\[
    Y\coloneqq\ims_T[\bar x],\qquad
    \bt'\coloneqq(T_y)_{y\in Y},\qquad
    L'\coloneqq\xset{n-j-1}{n\in L,\ n>j},
\]
and for each $m\in L'$ define
\[
    D'_m\coloneqq\xset{(z_y)_{y\in Y}\in\prod_{y\in Y}T_y(m)}
    {\prod_{i<d}\xset{z_y}{y\in\ims_T(x_i)}\subseteq D_{j+1+m}},
\]
so that $\dens(D'_m)=H_{j+1+m}(\bar x)$.\ValidationDetails{\leanverifiedat{BoringMilliken/DensitySplitConeMeasure.lean}{29}{splitDenseEvent_density: exact split cone density equals extension probability}\leanverifiedat{BoringMilliken/DensitySplitConeForest.lean}{56}{splitConeForest_branching: original coordinate branching bounds are inherited}\leanverifiedat{BoringMilliken/DensityConeTransport.lean}{134}{cone_treeWeight_eq_coneWeight: actual cone and conditional walk weights coincide}}

\begin{observation}\label{obs:cone-step}
    Let $0<k'\le\omega$ and let $\bs'\in\str_{k'}(\bt')$ have level function $\lambda':k'\to L'$ such that $\prod_{y\in Y}S'_y(q)\subseteq D'_{\lambda'(q)}$ for every $q<k'$. Define $\bs=(S_0,\dots,S_{d-1})$ by setting $\rr(S_i)\coloneqq x_i$ and $S_i(q+1)\coloneqq T_i\cap\bigcup_{y\in\ims_T(x_i)}S'_y(q)$ for $q<k'$. Then $\bs\in\str_{1+k'}(\bt)$ has level function $\lambda(0)\coloneqq j$ and $\lambda(q+1)\coloneqq j+1+\lambda'(q)\in L$, and satisfies $\prod_{i<d}S_i(q)\subseteq D_{\lambda(q)}$ for every $q<1+k'$.
\end{observation}\leanverifiedat{BoringMilliken/DensitySplitConeGluing.lean}{78}{glueSplitForest_good: synchronized strong-subtree gluing and goodness of every successor level}\ValidationDetails{\leanverifiedat{BoringMilliken/DensitySplitConeGluing.lean}{34}{glueSplitForest: actual synchronized strong forest on the exact shifted levels}\leanverifiedat{BoringMilliken/DensitySplitConeGluing.lean}{129}{glueSplitForest_good_zero: good root tuple}\leanverifiedat{BoringMilliken/DensityFiniteHeight.lean}{101}{glue_goodPrefix: finite good-prefix gluing}}
\begin{proof}
    Only levels $q+1\ge 1$ require checking. Given $\bar w=(w_0,\dots,w_{d-1})\in\prod_{i<d}S_i(q+1)$, each $w_i$ belongs to $S'_{y_i}(q)$ for a unique $y_i\in\ims_T(x_i)$. Choose arbitrary nodes $z_y\in S'_y(q)$ for $y\in Y\setminus\xset{y_i}{i<d}$ and put $z_{y_i}\coloneqq w_i$. Then $(z_y)_{y\in Y}\in\prod_{y\in Y}S'_y(q)\subseteq D'_{\lambda'(q)}$, so $\bar w\in D_{\lambda(q+1)}$.
\end{proof}

\begin{proof}[Proof of Theorem~\ref{thm:density-hl}]
    For $k=\omega$, repeatedly apply Lemma~\ref{lem:dense-extensions}, passing to $\bt'$, $L''=\{m\in L':\dens(D'_m)\geq\alpha/4\}$ and $(D'_m)_{m\in L''}$ at density $\alpha/4$ (inheriting the branching bounds $b_i$). For every $m\in\omega$, applying Observation~\ref{obs:cone-step} backwards to the first $m+1$ chosen root tuples gives a strong product of height $m+1$ with every selected product level contained in the corresponding $D_n$. These finite strong product subtrees agree on their common
initial levels, since the construction in
Observation~\ref{obs:cone-step} commutes with taking initial
segments. Their union is the desired $\bs\in\str_\omega(\bt)$.\ValidationDetails{\leanverifiedat{BoringMilliken/DensityInfinite.lean}{68}{denseApprox_coherent: coherence of all finite glued prefixes}\leanverifiedat{BoringMilliken/StrongFrontierLimit.lean}{133}{diagonalStrongForest: generic realization of coherent frontiers as an infinite strong forest}\leanverifiedat{BoringMilliken/DensityInfinite.lean}{91}{denseLimit_good: every diagonal selected level is good}}

    Now let $k<\omega$. If $b=1$, every level contains a single tuple and $N_k=k$ works trivially. Assume $b\ge 2$ (so $M\ge 2$) and proceed by induction on $k$, simultaneously for all sequences of trees with maximum branching bound at least $2$ and all densities. For $k=1$, choose any tuple in $D_n$ for some $n\in L$.

    Suppose $k\ge 2$. Put $E\coloneqq E_k(\bar b)\ge M$ and restrict $L$ to a subset of size $R\coloneqq\lceil(8/\varepsilon)^E\rceil$. Note that $b_i!/b_i^{b_i}=1$ when $b_i=1$, while $m^m/m!<\sum_{q=0}^\infty m^q/q!=e^m<3^m$ for $m\ge 2$. Since $u+v\le uv$ for $u,v\ge 2$, we have $\sum_{b_i\ge 2}b_i\le\prod_{b_i\ge 2}b_i=M$ and hence $1/\gamma<3^M$. For $k=2$, we have $R\ge 4^M/\alpha$, so $\gamma R\alpha>(4/3)^M>3/2$. Lemma~\ref{lem:dense-extensions} gives $j\in L$, $\bar x\in D_j$ and $n\in L$ with $H_n(\bar x)>0$ (so $n>j$); picking any tuple in $D'_{n-j-1}$ and applying Observation~\ref{obs:cone-step} with $k'=1$ yields height~$2$.\ValidationDetails{\leanverifiedat{BoringMilliken/DensityQuantitative.lean}{41}{density_height_two: actual height-two strong forest under the explicit root-average budget}\leanverifiedat{BoringMilliken/DensityBoundArithmetic.lean}{162}{finite_density_budget: height-two budget from the branching factorial estimate}}

    Finally, suppose $k\ge 3$ and put $E'\coloneqq E/M=\prod_{i<d}b_i^{\sum_{q=1}^{k-2}b_i^q}\ge b^b\ge 4$. Then $R\ge(8/\varepsilon)^{4M}\ge 2048^M/\alpha$, so $\gamma R\alpha>(2048/3)^M>12$ and Lemma~\ref{lem:dense-extensions} yields $j\in L$ and $\bar x\in D_j$ with $\frac1R\sum_{n\in L}H_n(\bar x)>\frac78\alpha$. Let $h_1\ge\dots\ge h_R$ be the decreasing rearrangement of the values $H_n(\bar x)$ for $n\in L$. Put $\theta_r\coloneqq 8r^{-1/E'}$ and $L_r\coloneqq\xset{n\in L}{H_n(\bar x)\ge\theta_r}$ for $1\le r\le R$. We claim that $h_r\ge\theta_r$ for some $r$, and hence $|L_r|\ge r=(8/\theta_r)^{E'}$. Otherwise, using $E'\ge4$ and $R^{-1/E'}\le(\varepsilon/8)^M=4^{-M}\alpha$, we have
    \[
        \begin{aligned}
            \frac1R\sum_{n\in L}H_n(\bar x)
            &<\frac8R\sum_{r=1}^R r^{-1/E'}\\
            &\le\frac8R\int_0^R t^{-1/E'}\,dt\\
            &=\frac{8E'}{E'-1}R^{-1/E'}\\
            &\le\frac{32}{3}\,4^{-M}\alpha\le\frac23\alpha,
        \end{aligned}
    \]
    a contradiction. Fix such an $r$. Since $|L_r|\ge(8/\theta_r)^{E'}>0$, picking any $n\in L_r$ gives $0<\theta_r\le H_n(\bar x)\le 1$ (so $8/\theta_r>1$), and every $n\in L_r$ satisfies $n>j$ and $\dens(D'_{n-j-1})\ge\theta_r$. Assigning the bound $b_i$ to each $y\in\ims_T(x_i)$ gives a bound tuple $\bar b_Y$ with $\max\bar b_Y=b$ (since the trees are pruned) and $E_{k-1}(\bar b_Y)=\prod_{i<d}b_i^{|\ims_T(x_i)|\sum_{q=0}^{k-3}b_i^q}\le E'$. Thus $|L_r|\ge\lceil(8/\theta_r)^{E_{k-1}(\bar b_Y)}\rceil$. Applying the induction hypothesis to $\bt'$ on $\xset{n-j-1}{n\in L_r}$ and invoking Observation~\ref{obs:cone-step} completes the proof.
\end{proof}\ValidationDetails{\leanverifiedat{BoringMilliken/DensityQuantitative.lean}{75}{finite_densityHL_quantitative: full quantitative finite induction using geometric threshold selection instead of the rank integral}\leanverifiedat{BoringMilliken/DensityBoundArithmetic.lean}{183}{finite_density_budget_large: higher-height numerical budget}\leanverifiedat{BoringMilliken/DensityBoundArithmetic.lean}{54}{gridGamma_lower_pow: branching factorial product lower estimate}\leanverifiedat{BoringMilliken/DensityBoundArithmetic.lean}{109}{densityTailExponent_ge_four: tail exponent is at least four}\leanverifiedat{BoringMilliken/DensityBoundArithmetic.lean}{128}{split_densityExponent_le: worst-case split exponent bounds the actual split exponent}}

\begin{remark}
    An alternative proof of the density Halpern--L\"auchli theorem and its uniform finite version for $b_i$-branching trees is given by Dodos and Kanellopoulos~\cite[Theorems~9.60 and~9.61]{dodos-kanellopoulos} via the density Carlson--Simpson theorem, yielding
    \[
        \mathrm{UDHL}(b_0,\dots,b_{d-1}\mid k,\varepsilon)
        \le \mathrm{DCS}\Bigl(\prod_{i<d}b_i,k-1,\varepsilon\Bigr)
        \qquad\text{for }k\ge 2
    \]
    (see~\cite[Equation~(9.189)]{dodos-kanellopoulos}), where the bounds on $\mathrm{DCS}$ obtained
in~\cite{dkt-density-cs} have Ackermann-type dependence
on the alphabet size~\cite[Section~2.6]{dkt-words}.

    Also, on trees that are not regularly branching, the choice of random-walk measure is essential: if the root has two children, one with two children of its own and the other with three, the two nodes below the first child occupy $2/5$ of the second level but have random-walk density $1/2$. Qualitatively (and with larger branching parameters), the extension to bounded branching can also be deduced from the constantly branching case: put $B_i\coloneqq\operatorname{lcm}\{1,\dots,\max(2,b_i)\}$ and map the $B_i$-branching tree to $T_i$ recursively by distributing the $B_i$ successors of each node equally among the immediate successors of its image. This pushes uniform level measure forward to the random-walk measure on $T_i$, and applying the theorem for $B_i$-branching trees to the preimages of $D_n$ and retaining one upstairs direction per immediate successor in $T_i$ yields a strong product subtree of $\bt$ on the same levels. Our direct proof avoids this inflation of the branching parameters.
\end{remark}

\subsection{Two consequences}

We now deduce Corollaries~\ref{cor:density-correlation} and~\ref{cor:density-last-level} from Lemma~\ref{lem:dense-extensions} and Theorem~\ref{thm:density-hl}.

\begin{proof}[Proof of Corollary~\ref{cor:density-correlation}]
    Apply Lemma~\ref{lem:dense-extensions}. Note that $\eta=\alpha/4$. If $L$ is infinite, we directly obtain $\bar x\in D$ with $H_n(\bar x)\ge\eta$ for infinitely many $n\in L$. If $L$ is finite, $|L|\ge 1/(\gamma\eta)=4/(\gamma\alpha)$ gives $\frac1{|L|}\sum_{n\in L}H_n(\bar x)\ge\frac58\alpha>2\eta$, so at least $\eta|L|$ terms of the sum are at least $\eta$ (as each term is at most $1$).

    Fix such an $n$ (so $n>j=|\bar x|_\bt$). By averaging over the choices of the extension maps $f_i$ for $i\in I$, we can fix them so that the probability that a random choice of the extension maps $f_i$ for $i\in J$ completes a grid contained in $D_n$ is at least $\eta$. For any $\bar y\in\prod_{i\in J}\ims_T(x_i)$ the tuple $(f_i(y_i))_{i\in J}$ is distributed according to the product of the cone weights above $\bar y$. Whenever the whole grid belongs to $D_n$, this tuple belongs to $D'_n$.
\end{proof}\ValidationDetails{\leanverifiedat{BoringMilliken/DensityBlockCorrelation.lean}{73}{gridProbability_condition_block: exact independent conditioning on either coordinate block}\leanverifiedat{BoringMilliken/DensityBlockCorrelation.lean}{90}{gridCorrelation: one supported fixed array works at the stated lower probability for every retained readout}}

Taking $J=\{d-1\}$ recovers the strong correlation theorem for dense level selections in~\cite[Theorem~1.5]{density-hl-correlation}. In that theorem the levels of the last tree corresponding to successive levels of the other trees need not be consecutive. To apply the corollary in this case, subdivide the edges of the other trees so that their successive levels are aligned with the corresponding levels of the last tree: put the branching immediately after each original level and then insert nodes with one successor. Add an initial path if necessary. This changes neither the densities on the original levels nor the branching bounds.

\begin{proof}[Proof of Corollary~\ref{cor:density-last-level}]
    For each $j\in L$, choose a random full extension map $f_j:T(j)\to T(n)$ by drawing $f_j(x)\in T_x\cap T(n)$ independently for each $x\in T(j)$ according to the cone weight in $T_x$. The expected density of $D_j\coloneqq\xset{\bar x\in\prod_{i<d}T_i(j)}{f_j[\bar x]\in D}$ is $\dens(D)\ge\varepsilon$. Fix maps $f_j$ for which $\dens(D_j)\ge\varepsilon$ for every $j\in L$, and apply Theorem~\ref{thm:density-hl} to $(D_j)_{j\in L}$. If $j\in L$ is the last selected level of the resulting strong product subtree, replace each node on that level by its image under $f_j$; since distinct nodes on level $j$ have disjoint cones, this yields $\bs\in\str_k(\bt)$ with $\lambda:k\to L$, $\lambda(k-1)=n$, and $\prod_{i<d}S_i(k-1)\subseteq D$.
\end{proof}\ValidationDetails{\leanverifiedat{BoringMilliken/DensityPullback.lean}{15}{independent_pullback_expectation: exact expected pullback density of the independent continuation law}\leanverifiedat{BoringMilliken/DensityLastLevel.lean}{40}{forest_dense_pullback: supported continuation map with at least the terminal density}\leanverifiedat{BoringMilliken/StrongTerminalFrontier.lean}{106}{terminalSelection_frontier_subset: strong terminal-frontier extension inside the chosen child cones}}

\subsection{Independent boring extensions and one-level extensions}\label{subsec:density-boring}\label{sec:fat-density}

We next transfer Theorem~\ref{thm:density-hl} to independent boring extension systems by working inside the pruned subtrees of boring nodes and completing all remaining branches along default paths.

\begin{proof}[Proof of Corollary~\ref{cor:density-boring}]
    Apply Theorem~\ref{thm:density-hl} to $(P_i)_{i<d}$. Keep the resulting roots and the prescribed extensions of immediate successors in $P_i$. At each step extend every remaining immediate successor in $T_i$ to the same next selected level along its default path. Independence ensures that the union of the prescribed paths and the additional default paths is boring, by checking the singleton restrictions at each skipped level. Each added node lies outside $P_i$: an immediate successor in $T_i$ of a selected node in $P_i$ that was not prescribed lies outside $P_i$, and descendants of nodes outside the downward-closed $P_i$ remain outside $P_i$. Thus the lifted strong product subtree has exactly the original boring tuples on its selected levels.
\end{proof}\ValidationDetails{\leanverifiedat{BoringMilliken/IndependentStrongLift.lean}{78}{liftStrong: actual completion to a strong subtree of the ambient tree}\leanverifiedat{BoringMilliken/IndependentStrongLift.lean}{80}{liftStrong_good: no new boring nodes on any selected frontier}\leanverifiedat{BoringMilliken/OrderedIndependentDensity.lean}{61}{independentStrongProduct_to_ordered: joint root and boundary maps are boring}}

The same argument, applying Corollary~\ref{cor:density-last-level} to $(P_i)_{i<d}$, gives the last-level density statement for independent boring extensions.\ValidationDetails{\leanverifiedat{BoringMilliken/OrderedIndependentDensity.lean}{132}{finite_ordered_independent_densityHL_last_level: independent boring transfer at the prescribed terminal level}} We now deduce Theorem~\ref{thm:fat-density} from the cone representation of $E(a,B)$.

\begin{proof}[Proof of Theorem~\ref{thm:fat-density}]
    Independence of $\B$ passes to the induced system on $\bu$, since boringness of an extension map in $\bu$ is checked along individual paths at each intervening level of $T$, and $(P_x)_{x\in X}$ are the pruned subtrees of boring nodes of $\bu$. Applying Corollary~\ref{cor:density-boring} to $\bu$ with $\bar b_X=(b_x)_{x\in X}$ and the tuples representing $\mathcal D$ yields $\bv\in\str_k^\B(\bu)$ with level function taking values in $L$. In~(i), take $C=\mathbf c$ of height $m+k$ from~\eqref{eq:tail-refinement}; then $E(a,\mathbf c)\subseteq\mathcal D$ by~\eqref{eq:next}. In~(ii), take $C\coloneqq\bv$ if $a=\emptyset$, and otherwise obtain $C$ of height $m+k$ by refining $\bw$ at level $m$ using $\bv$ on $e[X]$ and default strong subtrees sharing the level function of $\bv$ on $W(m)\setminus e[X]$ (as in Observation~\ref{obs:refine}, truncating at height $m+k$ when $k<\omega$); then $E(a,C)$ is parameterized by the boring tuples of $\bv$, giving $E(a,C)\subseteq\mathcal D$.
\end{proof}\ValidationDetails{\leanverifiedat{BoringMilliken/SchemeDensityFinite.lean}{32}{schemeDensityLift_finite: containment in the exact finite truncation}\leanverifiedat{BoringMilliken/StrongStepRealization.lean}{127}{strongStep_realize_endpoint: an arbitrary boring boundary map realizes a strong extension of the specified prefix}\leanverifiedat{BoringMilliken/StrongApproximationDensity.lean}{36}{strongStepApprox_mem_of_readout: the readout proves membership in the original approximation family}\leanverifiedat{BoringMilliken/EmptyStrongApproximationDensity.lean}{20}{strongRootApprox_mem_of_readout: the empty-prefix readout proves membership in the approximation family}\leanverifiedat{BoringMilliken/RelativeStrongEquivalence.lean}{111}{composeBoringApproxEquivContained: exact identification with the ambient boring finite approximations contained in the selected forest}\leanverifiedat{BoringMilliken/RelativeStrongApproximation.lean}{80}{composeBoringApprox_subcarrier_iff: containment in the composed infinite forest is reflected}}

\subsection{Comparison of the proofs}

The proofs in~\cite{density-hl-dkk,density-hl-dkt} proceed by induction on the number of trees, invoking the ordinary Halpern--L\"auchli theorem (via dense level selections) or quantitative Milliken's theorem (via a density increment argument). Here we obtain both the infinite and the uniform finite versions directly without invoking other Ramsey theorems, adapting an argument from the proof of the density Hales--Jewett theorem in~\cite{density-hj}.

It is instructive to compare this with Section~\ref{sec:hl}. In the proof of Lemma~\ref{lem:ind-step} we treat the boring immediate successors in the lexicographically first tree in increasing lexicographic order, and Claim~\ref{claim:stabilize} allows the previously treated paths (which lie to the left) to continue by default successors without changing their color. When prescribing a dense color class, by contrast, we must choose a root tuple for which many simultaneous extensions lie in the target set on many later levels. Counting pairs of hit levels along random branches provides many individual extensions, and Lemma~\ref{lem:grid-amplification} upgrades these to simultaneous extensions because any imbalance across immediate successors forces an upward drift in the grid probability $Q$ whose total sum telescopes. Passing from boring tuples in a product of cones to one-level extensions of a finite prefix is then the same in both settings, giving a quantitative density version of Axiom~A.4.

Note finally that even on a single $1$-branching tree, a density assumption on arbitrary two-level subtrees cannot yield a density version of Milliken's theorem for height three: among levels below $n$, the proportion of pairs at odd distance approaches $1/2$, yet among any three levels two have the same parity.

\section{An example: big Ramsey degrees of the homogeneous partial order}\label{sec:posets}

The universal homogeneous partial order $\posstr{P}$ has finite big Ramsey degrees. The original proof~\cite{hubicka-parameter-spaces,balko-et-al-posets} uses the Carlson--Simpson theorem. At that point, it seemed that the use of the Carlson--Simpson theorem was essential and that the result could not be obtained by Halpern--L\"auchli methods. (This impression was reinforced by unsuccessful attempts to find a forcing proof for poset coding trees.)

To illustrate our framework, we show that this is not the case. We first use our version of Milliken's theorem for strong subtrees of the regular all-amalgamation tree to bound the big Ramsey degrees. We then equip the same tree with dense coding nodes and use the theorem for extension schemes to obtain a Ramsey theorem for coding trees.

Let us recall the basic notions of structural Ramsey theory. Given structures $\posstr{A}$ and $\posstr{B}$, we denote by $\Emb(\posstr{A},\posstr{B})$ the set of all embeddings from $\posstr{A}$ to $\posstr{B}$. For a finite substructure $\posstr{A}$ of a countably infinite structure $\posstr{B}$, the \emph{big Ramsey degree} of $\posstr{A}$ in $\posstr{B}$ is the least $t\in\omega\cup\{\omega\}$ such that for every finite coloring $\chi$ of $\Emb(\posstr{A},\posstr{B})$ there exists $f\in\Emb(\posstr{B},\posstr{B})$ such that $\chi$ attains at most $t$ colors on $\Emb(\posstr{A},f(\posstr{B}))$. We say that $\posstr{B}$ has \emph{finite big Ramsey degrees} if the big Ramsey degree of every finite substructure $\posstr{A}$ of $\posstr{B}$ is finite.

\subsection{The regular all-amalgamation tree}\label{sec:poset-regular}

We follow~\cite[Section~4.2]{hubicka-parameter-spaces} verbatim in the construction of the universal partial order. We include the easy proof for completeness.

Fix the alphabet $\Alphabet=\{L,X,R\}$ endowed with the order $L<_{\mathrm{lxr}}X<_{\mathrm{lxr}}R$. We work with the regular all-amalgamation tree $\Alphabet^*$, allowing all words over $\Alphabet$. For $w,w'\in\Alphabet^*$ put $w\prec w'$ if there exists $i<\min(|w|,|w'|)$ such that
\begin{enumerate}[label=\textup{(\roman*)}]
    \item $(w_i,w'_i)=(L,R)$, and
    \item $w_j\le_{\mathrm{lxr}}w'_j$ for every $j<i$.
\end{enumerate}
Put $w\preceq w'$ if $w=w'$ or $w\prec w'$.
Denote by $\posstr{O}$ the structure with vertex set $O=\Alphabet^*$ ordered by $\preceq$. For words $w,w'$ of the same length put $w\unlhd w'$ if $w_i\le_{\mathrm{lxr}}w'_i$ for every $i<|w|$.

\begin{proposition}[{\cite{hubicka-parameter-spaces}}]\label{prop:poset-universal}
    The structure $\posstr{O}$ is a universal partial order.
\end{proposition}\leanverifiedat{BoringMilliken/PosetUniversal.lean}{150}{universalEmbedding: explicit order embedding of every bijectively enumerated partial order}\ValidationDetails{\leanverifiedat{BoringMilliken/PosetWords.lean}{39}{prec_trans: transitivity of the written L,R witness relation}\leanverifiedat{BoringMilliken/PosetWords.lean}{71}{preceq_antisymm: antisymmetry of its reflexive closure}\leanverifiedat{BoringMilliken/PosetUniversal.lean}{88}{encode_prec_iff: strict order is preserved and reflected}}
\begin{proof}
    It is easy to see that $\preceq$ is reflexive and antisymmetric. To verify transitivity, let $u\prec v\prec w$ and let $i,j$ be the respective witnesses. We have $i\ne j$, and $\min(i,j)$ witnesses $u\prec w$.

    Enumerate $\posstr{P}$ as $(p_i)_{i\in\omega}$. Define $\varphi:P\to\Alphabet^*$ by assigning to $p_i$ a word of length $2i+2$ such that for every $j\le i$,
    \[
        (\varphi(p_i)_{2j},\varphi(p_i)_{2j+1})=
        \begin{cases}
            (L,L)&\text{if }p_i<_{\posstr{P}}p_j,\\
            (R,R)&\text{if }p_j<_{\posstr{P}}p_i,\\
            (X,X)&\text{if }p_i\text{ and }p_j\text{ are incomparable},\\
            (L,R)&\text{if }i=j.
        \end{cases}
    \]
    Each of the two coordinates associated with $p_j$ is a monotone function of the vertex being encoded. Moreover, a pair $(L,R)$ in either coordinate witnesses a strict inequality in $\posstr{P}$. For comparable vertices the two coordinates associated with the earlier of them in the enumeration contain such a witness. Consequently $\varphi\in\Emb(\posstr{P},\posstr{O})$. Universality of $\posstr{P}$ gives the conclusion.
\end{proof}

On words of the same length, the relation $\prec$ records which comparisons are already witnessed, while $\unlhd$ records whether a new witness can still appear when extending the words. These are the lower and upper relations used in the level structures of~\cite[Definition~3.5 and Remark~3.7]{balko-et-al-posets}. When extending words simultaneously, we want to preserve and reflect both relations. Note also that, in general, $\prec$ does not imply $\unlhd$ (for example, $LR\prec RL$, but $LR\centernot\unlhd RL$). However, the implication does hold on every pairwise
compatible set of words in the sense of
\cite[Definition~3.3 and Proposition~3.6]{balko-et-al-posets}.

\smallskip
\paragraph{\textbf{Boring extensions}}

The Carlson--Simpson theorem allows one to work with a notion of boring extension which depends on the whole level (see~\cite[Section~6]{successor}). In contrast, the safe successor operation used in this paper can depend only on the prescribed extensions of nodes to the left. On the ternary tree $\Alphabet^*$, preserving and reflecting both relations violates ordered safety: for example, $X\unlhd R$ and $X\not\prec R$, so extending $R$ by $L$ forces $X$ to extend by $L$ (to preserve $\unlhd$), whereas extending $R$ by $R$ forbids extending $X$ by $L$ (to avoid creating $\prec$). Thus $X$ has no safe successor independent of the extension of $R$.

For this reason we represent the ternary tree using two binary trees.
The key idea is to view the three letters as the three
nonempty intervals in the two-element chain,
\[
    L=[0,0],\qquad X=[0,1],\qquad R=[1,1].
\]
We encode the lower and upper endpoints in separate
binary trees.
Formally, let $\bt=(T_0,T_1)$ consist of two disjoint copies of the $2$-branching tree $\{0,1\}^*$. Given $w\in\Alphabet^*$, define two binary words $\ell(w)$ and $u(w)$ of length $|w|$ coordinatewise according to the following table.
\[
    \begin{array}{c|ccc}
        &L&X&R\\ \hline
        \ell&0&0&1\\
        u&0&1&1
    \end{array}
\]
In this way we identify $w$ with the tuple $(\ell(w),u(w))$ in $T_0(|w|)\times T_1(|w|)$. 

On each level $T(n)$ of the underlying forest write $x\le_* y$ if $x\in T_i(n)$, $y\in T_j(n)$, $i\le j$ and $x_m\le y_m$ for every $m<n$ (here and below we use the binary words representing the nodes). Order the roots by $T_0$ before $T_1$ and the immediate successors by $0<1$. Thus $\lex$ extends the strict part $<_*$ of $\le_*$.

The point of this representation is that the two relations on $\Alphabet^*$ can now be controlled by the single partial order $\le_*$ on the forest. For words $w,w'$ of the same length we have
\[
    w\unlhd w'\quad\iff\quad
    \ell(w)\le_*\ell(w')\text{ and }u(w)\le_*u(w').
\]
Moreover,
\[
    \ell(w')\le_*u(w)\quad\iff\quad
    (w_j,w'_j)\ne(L,R)\text{ for every }j<|w|.
\]
Note that if $w\unlhd w'$, then $w\prec w'$ \textiff{} $\ell(w')\not\le_*u(w)$. Notice also that a tuple $(x,y)$ in the level product of the two trees represents a word in $\Alphabet^*$ \textiff{} $x\le_*y$. We thus only need to control inequalities of the form $x\le_*y$.

Given $X\subseteq T(n)$, declare a basic extension map $f:X\to T(n+1)$ \emph{boring} if for every $x,y\in\dom(f)$,
\[
    x\le_* y\implies f(x)_n\le f(y)_n.
\]

\begin{observation}\label{obs:poset-safe}
    The boring maps defined above form a boring extension system $\B$ for $\bt$. They preserve and reflect $\le_*$. Moreover, on any level $T(n)$, repeating an earlier bit ($x\mapsto x\cat x_j$ for $j<n$) is boring, and for every $v\in\Alphabet^*$, appending $\ell(v)$ on $T_0(n)$ and $u(v)$ on $T_1(n)$ is boring.
\end{observation}\leanverifiedat{BoringMilliken/PosetBinaryModel.lean}{217}{concreteBoringSystem: ordered-safe monotone extensions on the concrete regular binary forest}\ValidationDetails{\leanverifiedat{BoringMilliken/PosetBinaryModel.lean}{193}{concreteBinaryModel: the required binary level and child equivalences are realized}\leanverifiedat{BoringMilliken/RegularWordTree.lean}{231}{ambientTree: regular finite-alphabet rooted tree}\leanverifiedat{BoringMilliken/RegularWordTree.lean}{245}{ambient_level: word length equals the ambient level}\leanverifiedat{BoringMilliken/PosetBinaryModel.lean}{80}{lex_rank_lt: binary lexicographic enumeration}\leanverifiedat{BoringMilliken/PosetSafety.lean}{30}{insert_safe: safe bit depends only on prescribed earlier comparisons}\leanverifiedat{BoringMilliken/PosetBinary.lean}{157}{repeat_monotone: repeating an earlier bit is monotone}\leanverifiedat{BoringMilliken/PosetBinary.lean}{163}{appendLetter_monotone: appending the lower and upper bits of a letter is monotone}}
\begin{proof}
    Closure under restrictions is immediate. Given a prescribed map to the left of $x$, take the successor $x\cat 1$ if some prescribed $y$ with $y\le_* x$ is extended by $1$, and take $x\cat 0$ otherwise. If the former occurs and $x\le_* z$ for a prescribed $z$ to the right of $x$, then $y\le_* z$, forcing $z$ to be extended by $1$. Thus the choice is safe. Appending a bit cannot remove an earlier failure of a coordinatewise inequality. The last two assertions follow from the definition of $\le_*$ and the fact that $\ell(s)\le u(s)$ for every $s\in\Alphabet$.
\end{proof}

For $0<n\le\omega$ and $\bs\in\str_n^\B(\bt)$ with level function $\lambda$, write $F_i:\{0,1\}^{<n}\to S_i$ ($i\in\{0,1\}$) for the unique tree isomorphism preserving the order of immediate successors, where $\{0,1\}^{<\omega}\coloneqq\{0,1\}^*$. Then $F_i(x)$ has length $\lambda(|x|)$ and $F_i(x)_{\lambda(j)}=x_j$ for every $j<|x|$.
Since boring maps preserve and reflect $\le_*$ and the bits of $x$ and $y$ are reproduced at the coordinates $\lambda(j)$, we have $x\le_* y$ \textiff{} $F_i(x)\le_* F_j(y)$ for all $k<n$ and $x\in T_i(k)$, $y\in T_j(k)$. In particular, for every $w\in\Alphabet^{<n}$ the pair $(F_0(\ell(w)),F_1(u(w)))$ represents a word $F_\bs(w)\in\Alphabet^{\lambda(|w|)}$. When $n=\omega$, $(F_0,F_1)$ identifies $\B$ with the induced boring extension system on $\bs$: for every $0<m\le\omega$ and $\bu\in\str_m^\B(\bt)$ we have $\bu'\coloneqq(F_0[U_0],F_1[U_1])\in\str_m^\B(\bs)$ with $F_{\bu'}=F_\bs\circ F_\bu$, and every $\bv\in\str_m^\B(\bt)$ with $F_\bv[\Alphabet^{<m}]\subseteq F_\bs[\Alphabet^*]$ arises in this way (testing $w\in\{L,R\}^{<m}$ shows that each level of $\bv$ lies in a level of $\bs$, giving $\bv\in\str_m^\B(\bs)$).\leanverifiedat{BoringMilliken/PosetBinaryComposition.lean}{154}{compose_image: exact composition of ternary word maps}\ValidationDetails{\leanverifiedat{BoringMilliken/PosetBinaryComposition.lean}{174}{compose_sourceLevel_iff: exact composition of the selected binary node sets}\leanverifiedat{BoringMilliken/PosetBinaryFactor.lean}{97}{image_range_subset_iff_exists_compose: converse factorization at infinite height without thinning}\leanverifiedat{BoringMilliken/PosetBinaryFactor.lean}{115}{compose_finiteEmbedding: exact finite word-map composition}\leanverifiedat{BoringMilliken/PosetBinaryFactor.lean}{134}{embedding_range_subset_iff_exists_compose: converse factorization at every finite height}\leanverifiedat{BoringMilliken/PosetInducedSafety.lean}{251}{selectedPrescriptionEquiv_boring_iff: exact equivalence of all partial boring prescriptions}\leanverifiedat{BoringMilliken/PosetInducedSafety.lean}{219}{selectedIndexEquiv_target: the actual child maps commute}\leanverifiedat{BoringMilliken/PosetEndpointCriterion.lean}{58}{endpointMap_boring_iff: boringness of binary endpoint maps is equivalent to preservation of componentwise comparisons}\leanverifiedat{BoringMilliken/PosetBinaryRealization.lean}{231}{realize_node_word: realization of comparison-preserving free-split embeddings}}

\begin{lemma}\label{lem:poset-embedding}
    For every $0<n\le\omega$ and $\bs\in\str_n^\B(\bt)$, the map $F_\bs$ embeds $\posstr{O}\restr\Alphabet^{<n}$ into $\posstr{O}$. In particular, $F_\bs\in\Emb(\posstr{O},\posstr{O})$ when $n=\omega$.
\end{lemma}\leanverifiedat{BoringMilliken/PosetFiniteEmbedding.lean}{112}{strongProduct_embedding: the infinite boring strong product induces a poset order embedding}\ValidationDetails{\leanverifiedat{BoringMilliken/PosetFiniteEmbedding.lean}{99}{intrinsicFinite_embedding: the intrinsic finite boring strong product induces a poset order embedding}\leanverifiedat{BoringMilliken/PosetSchemeProjection.lean}{191}{nodeImage_iff: the recursive binary map enumerates precisely the actual selected source levels}\leanverifiedat{BoringMilliken/PosetSchemeProjection.lean}{338}{image_eq_of_initialPart_eq: the finite word embedding is independent of the completion}\leanverifiedat{BoringMilliken/PosetSchemeEmbedding.lean}{159}{image_prec_iff: strict order is preserved and reflected for arbitrary word lengths}\leanverifiedat{BoringMilliken/PosetBinaryScheme.lean}{73}{nodeImage_star_iff: selected binary nodes preserve and reflect componentwise comparisons}\leanverifiedat{BoringMilliken/PosetSchemeEmbedding.lean}{122}{image_split_prefix: the next source letter is reproduced at the free split}}
\begin{proof}
    We verify that $\prec$ is preserved and reflected. Consider initial segments $w,w'$ of the same length of two words in $\Alphabet^{<n}$. By the equivalences above and Observation~\ref{obs:poset-safe}, boring extensions preserve and reflect $\unlhd$. They cannot introduce a new comparison: if $w\centernot\unlhd w'$, an earlier failure of the upper relation prevents a new witness, and if $w\unlhd w'$ but $w\not\prec w'$, the inequality $\ell(w')\le_*u(w)$ is preserved and rules out a new witness. A witness already present remains a witness.

    At each coordinate $\lambda(j)$ the two letters of the original words are reproduced. Whether they introduce a witness is determined by the two letters and the relation $\unlhd$ on their preceding initial segments, which is unchanged by the boring extensions. Proceeding from the empty words to the end of the shorter word gives the equivalence, and injectivity follows from the coordinate identities and strict monotonicity of $\lambda$.
\end{proof}

\smallskip
\paragraph{\textbf{Envelopes}}

The following observation plays the role of envelopes for parameter spaces in~\cite{hubicka-parameter-spaces}.

\begin{lemma}\label{lem:poset-envelopes}
    For every $k<\omega$ there exists $h<\omega$ such that for every $\bs\in\str_\omega^\B(\bt)$, every $k$ words in $F_\bs[\Alphabet^*]$ are contained in $F_\bu[\Alphabet^{<h}]$ for some $\bu\in\str_h^\B(\bs)$.
\end{lemma}\leanverifiedat{BoringMilliken/PosetEnvelopeCover.lean}{99}{boundedEnvelope: the actual relative finite envelope of height 1+k+4^k contains every prescribed word}\ValidationDetails{\leanverifiedat{BoringMilliken/PosetEnvelope.lean}{48}{marks_card: the marked-level bound}\leanverifiedat{BoringMilliken/PosetEnvelopeSchedule.lean}{40}{schedule_terminal: every terminal level lies within the common bounded height}\leanverifiedat{BoringMilliken/PosetEnvelopeCover.lean}{21}{choices_route_step: each skipped split follows both prescribed endpoint routes}\leanverifiedat{BoringMilliken/PosetEnvelopeCover.lean}{88}{compressed_endpoints_mem: the two endpoints of every word belong to the projected finite envelope}\leanverifiedat{BoringMilliken/SchemeCompression.lean}{148}{compress_rangeSubscheme: compression gives an actual relative subscheme}\leanverifiedat{BoringMilliken/SchemeCompression.lean}{169}{compress_trace_mem: every route respecting omitted basic choices survives compression}}
\begin{proof}
    Write the given words as $F_\bs(w^0),\dots,F_\bs(w^{k-1})$ with $w^i\in\Alphabet^*$, and put $m\coloneqq\max_{i<k}|w^i|$ (for $k=0$ the assertion is trivial). Mark level zero, the terminal levels $|w^i|$ for $i<k$, and the first occurrence of every column
    \[
        (w^0_j,\dots,w^{k-1}_j),\qquad j<m,
    \]
    using an additional symbol whenever $j\ge |w^i|$. At most $h\coloneqq 1+k+4^k$ levels are marked.

    Extend the increasing enumeration of the marked levels by
consecutive levels beyond the last mark. Let $\bf$ be a
boring extension scheme with $\pi(\bf)=\bs$ and level
function $\lambda$. We construct a subscheme of $\bf$
retaining precisely the levels in this enumeration. At every omitted free split $j$, let $i<j$ be the first occurrence of the column at $j$ and choose the basic map repeating the bit in the ambient coordinate $\lambda(i)$. By Observation~\ref{obs:poset-safe} these maps are boring, so the resulting scheme is a boring subscheme of the original scheme. The equality of the columns ensures that both endpoint paths of every word continuing past level $j$ are followed at this split. Since all terminal levels are marked, the height-$h$ approximation of the projected subscheme is the required $\bu$.
\end{proof}

\begin{theorem}[{\cite{hubicka-parameter-spaces}}]\label{thm:poset-brd}
    The universal homogeneous partial order has finite big Ramsey degrees.
\end{theorem}\leanverifiedat{BoringMilliken/PosetEnvelopeCover.lean}{175}{bigRamsey_universal: every countably infinite universal partial order has finite big Ramsey degrees}\ValidationDetails{\leanverifiedat{BoringMilliken/PosetEnvelopeCover.lean}{144}{bigRamsey_allAmalgamation: the unconditional theorem for the regular word poset}\leanverifiedat{BoringMilliken/PosetEnvelopeCover.lean}{119}{bigRamsey_poset: bounded envelope and scheme Milliken give the finite colour bound}\leanverifiedat{BoringMilliken/PosetEnvelopeCover.lean}{165}{allAmalgamation_countable: the regular word poset is countable}\leanverifiedat{BoringMilliken/PosetRamseyTransfer.lean}{31}{factorEmbedding_apply: factorization through an order embedding with containing range}\leanverifiedat{BoringMilliken/PosetRamseyTransfer.lean}{49}{finiteEmbeddings_card: number of embedding patterns is bounded by the number of all maps}}
\begin{proof}
    Fix embeddings $\varphi\in\Emb(\posstr{P},\posstr{O})$ and $\psi\in\Emb(\posstr{O},\posstr{P})$, a finite partial order $\posstr{A}$ on $k$ vertices, and a finite coloring $\chi$ of $\Emb(\posstr{A},\posstr{P})$. Choose $h$ as in Lemma~\ref{lem:poset-envelopes}.

    Fix an enumeration of all maps $\alpha:A\to\Alphabet^{<h}$. Color each $\bu\in\str_h^\B(\bt)$ by the vector recording, for each $\alpha$, the color $\chi(\psi\circ F_\bu\circ\alpha)$ whenever $F_\bu\circ\alpha\in\Emb(\posstr{A},\posstr{O})$, and an extra symbol otherwise. By Corollary~\ref{cor:milliken} there is $\bs\in\str_\omega^\B(\bt)$ such that this vector is constant on $\str_h^\B(\bs)$.

    Put $f\coloneqq\psi\circ F_\bs\circ\varphi\in\Emb(\posstr{P},\posstr{P})$. Every embedding in $\Emb(\posstr{A},f(\posstr{P}))$ has the form $\psi\circ e$ for some $e\in\Emb(\posstr{A},F_\bs(\posstr{O}))$. By Lemma~\ref{lem:poset-envelopes} there are $\bu\in\str_h^\B(\bs)$ and $\alpha:A\to\Alphabet^{<h}$ with $e=F_\bu\circ\alpha$, so $\chi(\psi\circ e)$ appears in the constant color vector, whose length depends only on $k$.
\end{proof}

\subsection{Coding trees}\label{sec:poset-coding}

In the proof of Proposition~\ref{prop:poset-universal} we represented each vertex $p_i$ of $\posstr{P}$ by a word $\varphi(p_i)$ of length $2i+2$. Thus we can mark one word on each level of $\Alphabet^*$ so that the marked words, ordered by $\preceq$, contain a copy of $\posstr{P}$. Does a version of Milliken's theorem hold in which embeddings are required to take marked words to marked words?

A \emph{poset coding tree} $\posstr{D}$ of height $0<h\le\omega$ is the tree $\Alphabet^{<h}$ with one distinguished word $c_k^{\posstr{D}}\in\Alphabet^k$, called a \emph{coding node}, on each level $k<h$. Here $\Alphabet^{<\omega}=\Alphabet^*$.

Fix an infinite poset coding tree $\posstr{C}$ and write $c_m\coloneqq c_m^{\posstr{C}}$. Its coding nodes are \emph{dense} if every word in $\Alphabet^*$ is an initial segment of some $c_m$ (this is not the density in the sense of Section~\ref{sec:density-versions}). For example, we can construct a poset coding tree with dense coding nodes containing a copy of $\posstr{P}$ as follows. Put $c_{2i+2}=\varphi(p_i)$ for every $i\in\omega$, where $\varphi$ is the embedding from the proof of Proposition~\ref{prop:poset-universal}. This leaves all odd levels available to ensure density. Enumerate $\Alphabet^*$ and, for each word, choose an extension of it as the coding node on a previously unused odd level. Choose the remaining coding nodes arbitrarily.

An \emph{embedding} of $\posstr{D}$ into $\posstr{C}$ is a map $F_\bs$ as in the preceding subsection, where $\bs\in\str_h^\B(\bt)$ has level function $\lambda$ and
\[
    F_\bs(c_k^{\posstr{D}})=c_{\lambda(k)}\qquad\text{for all } k<h.
\]
Write $\Emb(\posstr{D},\posstr{C})$ for the set of such maps. By Lemma~\ref{lem:poset-embedding}, each of them restricts to an embedding of the partial orders induced on the coding nodes.

For $F\in\Emb(\posstr{C},\posstr{C})$, write $\Emb(\posstr{D},F(\posstr{C}))$ for the embeddings of $\posstr{D}$ into $\posstr{C}$ whose range is contained in $F[\Alphabet^*]$. By the factorization described just before Lemma~\ref{lem:poset-embedding},
\[
    \Emb(\posstr{D},F(\posstr{C}))
    =\xset{F\circ p}{p\in\Emb(\posstr{D},\posstr{C})}.
\]
Indeed, each level of $F(\posstr{C})$ contains exactly one coding node of $\posstr{C}$, namely the image of the corresponding coding node under $F$. Thus if $F\circ p$ preserves coding nodes, so does $p$. Moreover, if the coding nodes of $\posstr{C}$ are dense, their images are dense in $F(\posstr{C})$ in the inherited tree order.

For a tree of height one, coloring its embeddings into $\posstr{C}$ amounts to coloring the coding nodes of $\posstr{C}$, since every coding node can be the image of the root by Observation~\ref{obs:poset-safe}. For larger heights, the color may depend on the images of all the words in the finite tree.

\begin{theorem}\label{thm:poset-coding}
    Let $\posstr{A}$ be a finite poset coding tree and let $\posstr{C}$ be an infinite poset coding tree with dense coding nodes. For every finite coloring of $\Emb(\posstr{A},\posstr{C})$ there exists $F\in\Emb(\posstr{C},\posstr{C})$ such that $\Emb(\posstr{A},F(\posstr{C}))$ is monochromatic.
\end{theorem}\leanverifiedat{BoringMilliken/PosetCodingRamsey.lean}{188}{finiteCodingTreeRamsey: the finite coding-tree Ramsey theorem for genuine induced word embeddings}\ValidationDetails{\leanverifiedat{BoringMilliken/PosetCodingSelection.lean}{110}{codingLift_coding: the recursive lift preserves every distinguished coding node}\leanverifiedat{BoringMilliken/PosetCodingSelection.lean}{116}{selectedWords_unique: the selected coding words are unique}\leanverifiedat{BoringMilliken/PosetCodingCoherence.lean}{128}{codingLift_prefix: finite-prefix independence of the lift}\leanverifiedat{BoringMilliken/PosetCodingPrefix.lean}{272}{lift_image_suffix: the final coding map just appends the chosen suffix}\leanverifiedat{BoringMilliken/PosetCodingIntervals.lean}{108}{intervalMap_val: exact regrouping of all omitted maps}\leanverifiedat{BoringMilliken/PosetCodingFactor.lean}{124}{exists_relativeLift: every relative full scheme factors through a relative compressed scheme}\leanverifiedat{BoringMilliken/PosetCodingRamsey.lean}{120}{finiteCodingLift_factor: every contained coding embedding occurs as a finite lifted embedding}\leanverifiedat{BoringMilliken/PosetCodingRamsey.lean}{215}{codingNodes_universal: dense coding nodes contain every countably infinite partial order}}

\begin{proof}
    Use induction to find $0=a_0<a_1<\cdots$ and, for each $i\in\omega$ and $w\in\Alphabet^{a_i}$, a coding node $c_{m(w)}=w\cat v_w$ with $a_i\le m(w)<a_{i+1}$: given $a_i$, use density to choose the finitely many extensions and then take $a_{i+1}$ larger than all their lengths. Thus, in each \emph{block} $[a_i,a_{i+1})$, every word on the first level has an extension which is a coding node in the same block.

    Let $\bt'$ consist of the levels $T'(i)\coloneqq T(a_i)$ with the inherited $\lex$ orders. Declare a basic extension map in $\bt'$ to be $\B'$-boring
    \textiff{} it is $\B$-boring in $\bt$. Since the safe successor
    rule applies to longer maps, condition~\ref{it:bd2} holds
    in $\bt'$ as well.

 For each $w\in\Alphabet^{a_i}$ we prepare two maps
\[
    d_w:T(a_i)\to T(m(w)),\qquad
    e_w:T(m(w)+1)\to T(a_{i+1}),
\]
where $d_w$ appends $\ell(v_w)$ in $T_0$ and $u(v_w)$ in $T_1$, and $e_w$ appends zeros in both trees. Both maps are full and boring by Observation~\ref{obs:poset-safe}. In terms of words, $d_w$ appends $v_w$ to every word on level $a_i$, in particular taking $w$ to the coding node $c_{m(w)}$.

    Let $\posstr{D}$ be a poset coding tree of height $h$ and let $\bf=\indset{f_k}{k<h}\in\es_h^{\B'}(\bt')$. At step $k$ the map $f_k$ takes us to the start of block $i_k\coloneqq\lambda_\bf(k)$. For any choice of words $w_k\in\Alphabet^{a_{i_k}}$, write $d_k=d_{w_k}$, $e_k=e_{w_k}$ and $e_{-1}=\operatorname{id}_{T(0)}$. The maps
    \[
        \tilde f_k\coloneqq d_k\circ f_k\circ e_{k-1},\qquad k<h,
    \]
    form a scheme $\tilde{\bf}\in\es_h^\B(\bt)$ with level function $k\mapsto m(w_k)$. We claim that there is a unique choice of words $w_k$ for which
    \begin{equation}\label{eq:coding-choice}
        F_{\pi(\tilde{\bf})}(c_k^{\posstr{D}})=c_{m(w_k)}\qquad\text{for every }k<h.
    \end{equation}

    Suppose that $w_0,\dots,w_{k-1}$ have already been chosen. The prefix of length $a_{i_k}$ of $F_{\pi(\tilde{\bf})}(c_k^{\posstr{D}})$ is then uniquely determined, since the only part of $\tilde f_k$ depending on $w_k$ is $d_k$, which only appends letters beyond level $a_{i_k}$. Denote this prefix by $w$. Thus~\eqref{eq:coding-choice} at step $k$ amounts to
\[
    w\cat v_{w_k}=w_k\cat v_{w_k}.
\]
This holds exactly when $w_k=w$, proving the claim.

Put
    \[
        E(\posstr{D},\bf)\coloneqq F_{\pi(\tilde{\bf})}\in\Emb(\posstr{D},\posstr{C}).
    \]

    \smallskip
    
    Let $n$ be the height of $\posstr{A}$ and $\chi$ a finite coloring of $\Emb(\posstr{A},\posstr{C})$. Color each $\bf\in\es_n^{\B'}(\bt')$ by $\chi(E(\posstr{A},\bf))$. Applying Theorem~\ref{thm:milliken-es} to the scheme of identity maps in $\bt'$ gives $\bg\in\es_\omega^{\B'}(\bt')$ with $\es_n^{\B'}(\bg)$ monochromatic. Put $F\coloneqq E(\posstr{C},\bg)$ and let $i_r,w_r,d_r,e_r$ be the block indices, words and maps in the construction of $\tilde{\bg}$.

    It remains to show that every $G\in\Emb(\posstr{A},F(\posstr{C}))$ is of the form $E(\posstr{A},\bh)$ for some $\bh\in\es_n^{\B'}(\bg)$. By the factorization above, $G=F_\bu$ for some $\bu\in\str_n^\B(\pi(\tilde{\bg}))$. By Observation~\ref{obs:es-str} we can write $\bu=\pi(\bw)$ for some $\bw=\indset{W_k}{k<n}\in\es_n^\B(\tilde{\bg})$.

    Choose a strictly increasing map $\mu:n\to\omega$ and boring basic extension maps
\[
    q_r:\range(\tilde g_r)\to T(m(w_r)+1)
    \qquad\text{for }r<\mu(n-1),\ r\notin\range(\mu)
\]
witnessing $\bw\preceq\tilde{\bg}$. For each such $r$, put
\[
    Q_r\coloneqq e_r\circ\overline{q_r}\circ d_r
    :T'(i_r)\to T'(i_r+1).
\]
Since each $Q_r$ is $\B'$-boring, $\mu$ and the maps
$Q_r\restr\range(g_r)$ determine a subscheme
$\bh\in\es_n^{\B'}(\bg)$ with $\lambda_\bh(k)=i_{\mu(k)}$.

Since $\overline{q_r}$ agrees with $q_r$ on $\range(\tilde g_r)$, we have
    \[
        \tilde g_{r+1}\circ q_r\circ\tilde g_r
        =d_{r+1}\circ(g_{r+1}\circ Q_r\circ g_r)\circ e_{r-1}.
    \]
    Grouping the same three factors at every omitted index gives
    \[
        W_k=d_{\mu(k)}\circ h_k\circ e_{\mu(k-1)}
        \qquad\text{for every }k<n,
    \]
    where $\mu(-1)=-1$. The $k$-th level of $\pi(\bw)$ lies at level $m(w_{\mu(k)})$ of $\bt$. Since $G=F_{\pi(\bw)}$ takes coding nodes to coding nodes, we have
    \[
        G(c_k^{\posstr{A}})=c_{m(w_{\mu(k)})}\qquad\text{for every }k<n.
    \]
    Thus the words $w_{\mu(k)}$ satisfy~\eqref{eq:coding-choice} for $\posstr{A}$ and $\bh$. By uniqueness, $E(\posstr{A},\bh)=G$, as desired.
\end{proof}

The construction also shows that the coding nodes of every
$\posstr{C}$ as in the theorem contain a copy of $\posstr{P}$
under $\preceq$. Indeed, let $\posstr{D}$ be any infinite poset
coding tree with $c_{2i+2}^{\posstr{D}}=\varphi(p_i)$ for every
$i\in\omega$, where $\varphi$ is the embedding from the proof
of Proposition~\ref{prop:poset-universal}. Taking $\bf$ to be
the scheme of identity maps in $\bt'$, we obtain the desired
embedding $E(\posstr{D},\bf)\circ\varphi$ by
Lemma~\ref{lem:poset-embedding}.

\begin{remark}
    Theorem~\ref{thm:poset-coding} answers a variant of~\cite[Question~3.10]{balko-et-al-posets}. That question concerns aged embeddings of trees of realized $1$-types. Here we work with the full word tree and embeddings induced by a pair of maps on the two binary trees.
\end{remark}

\section*{Acknowledgements}

We would like to thank Stevo Todor\v{c}evi\'c for useful discussions which improved the quality of this paper.

\section*{Lean formalisation}
The main Ramsey, Ellentuck, and density theorems and the poset applications have been formalised in Lean~4, using ordered forests and explicit representation maps for the approximation spaces. The formalisation, precise statement correspondence, and verification instructions are available in the \href{\leanrepo}{Lean library}. The linked marks identify checked statements (\textsf{Lean\,\ensuremath{\checkmark}}) and auxiliary representation or interface lemmas (\textsf{Lean\,rel.}); unmarked material is not claimed to be formalised.

\section*{Use of AI tools}
This project started with a fully human proof and write-up of the Halpern--L\"auchli theorem with a slightly different formulation of boring extension systems. Subsequently, we used AI for the following:
\begin{itemize}
    \item When applying the theorem in a separate project, ChatGPT Sol 6.2 found a stronger formulation which follows by the same proof and which we now use.
    \item ChatGPT Astra 6.3 was used during editing to improve the presentation. In particular, it isolated Claim~\ref{claim:branches}.
    \item First drafts of Sections~\ref{sec:abstract-ellentuck},
    \ref{sec:density-versions}, and~\ref{sec:posets} were written
    by ChatGPT Sol 6.2 following our
    specification of the contents and were subsequently edited
    by us. In particular, Section~\ref{sec:density-versions}
    contains manual adaptations of the proof of the density
    Hales--Jewett theorem in~\cite{density-hj}.
    \item ChatGPT Sol 6.2, ChatGPT Astra 6.3, and Gemini Carbon were also used for proofreading, and ChatGPT Terra 6.1 and Sol 6.2 generated the accompanying Lean code.
\end{itemize}
We take full responsibility for the paper and are proud of it.

\emergencystretch=1em
\printbibliography

\end{document}